\documentclass[11pt,reqno]{amsart}
\usepackage[T1]{fontenc}
\usepackage{lmodern}
\usepackage[hmargin=1.15in,vmargin=1.10in]{geometry}
\usepackage{mathtools,amssymb,microtype,enumitem}
\usepackage{xcolor}
\usepackage[colorlinks=true,linkcolor=blue!50!black,citecolor=blue!50!black,urlcolor=blue!50!black]{hyperref}
\newtheorem{theorem}{Theorem}[section]
\newtheorem{lemma}[theorem]{Lemma}
\newtheorem{proposition}[theorem]{Proposition}
\newtheorem{corollary}[theorem]{Corollary}
\theoremstyle{remark}
\numberwithin{equation}{section}
\newcommand{\D}{\mathbb D}\newcommand{\T}{\mathbb T}
\newcommand{\BMOA}{\mathrm{BMOA}}\newcommand{\VMOA}{\mathrm{VMOA}}
\newcommand{\norm}[1]{\lVert#1\rVert}
\DeclareMathOperator{\arctanh}{arctanh} 

\begin{document}
\title[Essential norms of   differences of composition operators on BMOA]{Essential norms of differences of composition operators on BMOA}
\author{Yecheng Shi}
\address{Yecheng Shi: School of Mathematics and Statistics, Lingnan Normal University, Zhanjiang 524048, Guangdong, P.~R.~China}
\email{09ycshi@sina.cn}
\author{Xiangling Zhu}
\address{Xiangling Zhu: University of Electronic Science and Technology of China, Zhongshan Institute, Zhongshan 528402, Guangdong, P.~R.~China}
\email{jyuzxl@163.com}
\thanks{Corresponding author: Xiangling Zhu.}

\date{}

\begin{abstract}

Let $\varphi,\psi$ be analytic self-maps of the unit disk.
We prove that
\[
 \norm{C_\varphi-C_\psi}_e  \asymp\limsup_{n\to\infty} \norm{\varphi^n-\psi^n}_{\BMOA} \asymp\limsup_{|c|\to1^-}\norm{(C_\varphi-C_\psi)\sigma_c}_*,
\]
where $\sigma_c(z)=(c-z)/(1-\bar c z)$. We further show that every noncompact difference $C_\varphi-C_\psi$ fixes a copy of $c_0$ contained in $\VMOA$.
Consequently, compactness, weak compactness, strict singularity, complete continuity and unconditional convergence of $C_\varphi-C_\psi$ are equivalent.
The essential norm is also comparable to the distances to the weakly compact and strictly singular operators.  
\end{abstract}
\maketitle

\section{Introduction and main results}\label{sec:introduction}

Let $\D$ be the open unit disk in the complex plane $\mathbb{C}$, $\T$ its boundary, and $dm$ and $dA$ the normalized arclength
measure on $\T$ and the area measure $dA(z)=\pi^{-1}\,dx\,dy$ on $\mathbb C$, normalized so that $\int_\D dA=1$, respectively. Let $H(\D)$ denote the space of all analytic
functions on $\D$. For $1\le p<\infty$, we denote by $H^p$ the usual Hardy space and by $\norm{\cdot}_p$ the norm in $H^p$ or $L^p(m)$, as appropriate.
We write $f^*$ for the nontangential boundary values of $f$, whenever they exist almost everywhere on $\T$. For an analytic self-map $\chi$ of $\D$, the composition operator $C_\chi$ on $H(\D)$ is defined by $C_\chi f=f\circ\chi$.

The spaces $\BMOA$ and $\VMOA$ consist of functions in $H^2$ whose boundary values have bounded and vanishing mean oscillation on $\T$, respectively.
Let $\sigma_a(z)=\frac{a-z}{1-\bar a z}$, $a\in\D$, be the automorphism of $\D$ interchanging $0$ and $a$.
For $f\in H^2$, put
\[
 \gamma(f,a)=\norm{f\circ\sigma_a-f(a)}_2, \qquad \norm{f}_*=\sup_{a\in\D}\gamma(f,a).
\]
It is well known that $f\in H^2$ belongs to $\BMOA$ if and only if $\norm{f}_*<\infty$.
The space $\BMOA$ is a Banach space under the norm $$\norm{f}_{\BMOA}=|f(0)|+\norm{f}_*.$$
Moreover, $\VMOA$ is the closed subspace of $\BMOA$ consisting of those $f$ for which $\gamma(f,a)\to0$
as $|a|\to1^-$. For further properties of $\BMOA$ and $\VMOA$, we refer to \cite{Garnett,Girela,Zhu}.

Bourdon, Cima and Matheson \cite{BCM} first characterized compactness of $C_\varphi$ on $\BMOA$ by a vanishing
Carleson measure condition involving $f\circ\varphi$. Smith \cite{WS} subsequently characterized compactness
in terms of the Nevanlinna counting function and the boundary values of $\varphi$.
Wulan \cite{Wulan} later proved that $C_\varphi$ is compact on $\BMOA$ if and only if
\[
 \lim_{n\to\infty}\norm{\varphi^n}_*=0 \quad\text{and}\quad  \lim_{|c|\to1^-}\norm{C_\varphi\sigma_c}_*=0.
\]
Each of these two conditions was subsequently shown to characterize compactness on its own.
Wulan, Zheng and Zhu \cite{WZZ} proved that the first condition suffices. Laitila, Nieminen, Saksman and Tylli
\cite{LNST} showed that the Nevanlinna counting function condition in Smith's criterion alone characterizes
compactness, and consequently that the second condition in Wulan's criterion also suffices. They also proved that compactness and weak compactness
of $C_\varphi$ on $\BMOA$ are equivalent. The power and M\"obius tests for compactness also hold on the Bloch space $\mathcal B$.
Wulan, Zheng and Zhu \cite{WZZ} proved that $C_\varphi$ is compact on $\mathcal B$ if and only if
$\norm{\varphi^n}_{\mathcal B}\to0$ as $n\to\infty$, while Tjani \cite{Tjani} had earlier characterized
compactness of $C_\varphi$ on $\mathcal B$ by the condition $\norm{C_\varphi(\sigma_c-c)}_{\mathcal B}\to0$ as $|c|\to1^-$.

For a bounded operator $L$ on a Banach space $X$, we denote its essential norm by $\norm{L}_{e,X}$,
the distance from $L$ to the compact operators on $X$. When $X=\BMOA$, we simply write $\norm{L}_e$.
On both $\BMOA$ and the Bloch space $\mathcal B$, the essential norm of $C_\varphi$ can be described
in terms of the powers of $\varphi$. On the Bloch space, Zhao \cite{Zhao} obtained the formula
\[
 \norm{C_\varphi}_{e,\mathcal B}  =\frac{e}{2}\limsup_{n\to\infty}   \norm{\varphi^n}_{\mathcal B}.
\]
On $\BMOA$, Galindo, Laitila and Lindstr\"om \cite{GLL} proved that
\[
 \norm{C_\varphi}_{e,\BMOA}  \asymp\limsup_{n\to\infty}\norm{\varphi^n}_*,
\]
and also characterized the essential norm of $C_\varphi$ in terms of the Nevanlinna counting function.

Throughout this paper, let $\varphi$ and $\psi$ be analytic  self-maps of $\D$.
On the Bloch space $\mathcal B$, Nieminen \cite{Nieminen} characterized compactness and weak compactness of $C_\varphi-C_\psi$.
Shi and Li \cite[Theorem~1]{ShiLi} subsequently obtained the essential norm estimates
\[
\begin{aligned}
 \norm{C_\varphi-C_\psi}_{e,\mathcal B} &\asymp\limsup_{n\to\infty}          \norm{\varphi^n-\psi^n}_{\mathcal B}\\
 &\asymp\limsup_{|c|\to1^-}\norm{(C_\varphi-C_\psi)\sigma_c}_{\mathcal B}    +\limsup_{|c|\to1^-}       \norm{(C_\varphi-C_\psi)(\sigma_c^2)}_{\mathcal B}.
          \end{aligned}
\]
For compact differences on Hardy spaces, see also \cite{CCKP}.
More recently, Fan, Lu and Yang \cite{FLY} studied compactness of $C_\varphi-C_\psi$ on $\BMOA$.
Their Theorem~3.8 also relates compactness on $\BMOA$ to compactness on $\mathrm{BMO}$.
As in \cite{BCM}, their compactness conditions involve functions $f\in\BMOA$ rather than just the symbols $\varphi$ and $\psi$.
The essential norm estimates on $\mathcal B$  motivates us to ask whether
the essential norm of $C_\varphi-C_\psi$ on $\BMOA$ can be characterized in terms of $\varphi^n-\psi^n$ or $\sigma_c\circ\varphi-\sigma_c\circ\psi$.
In addition, both operators may be noncompact even when their difference is compact. The issue is to recover the cancellation of the two symbols from a single family of M\"obius functions. In contrast to the case of Bloch space, our estimate on $\BMOA$ will not require tests involving $\sigma_c^2$.  

Put
\[    
E(C_\varphi-C_\psi) =\limsup_{n\to\infty}   \norm{\varphi^n-\psi^n}_{\BMOA}, \qquad
 \mathfrak m(C_\varphi-C_\psi)=\limsup_{|c|\to1^-}   \norm{\sigma_c\circ\varphi-\sigma_c\circ\psi}_*.
\]
We state our main results  as follows.

\begin{theorem}\label{thm:main} There exists a constant $C>0$ such that
\begin{equation}\label{eq:main}
 \max\{E(C_\varphi-C_\psi) ,\mathfrak m(C_\varphi-C_\psi)\}\le\norm{C_\varphi-C_\psi}_e  \le C\mathfrak m(C_\varphi-C_\psi)\le 2C E(C_\varphi-C_\psi) .
\end{equation}
\end{theorem}

\begin{corollary}\label{cor:compactness}
The following statements are equivalent.
\begin{enumerate}[label=\textup{(\roman*)},leftmargin=2.2em]
 \item $C_\varphi-C_\psi$ is compact on $\BMOA$.
 \item $\norm{\varphi^n-\psi^n}_{\BMOA}\to0$       as $n\to\infty$.
 \item $\norm{\sigma_c\circ\varphi-\sigma_c\circ\psi}_*  \to0$ as $|c|\to1^-$.
\end{enumerate}
\end{corollary}

The essential norm of $L$ admits an equivalence relation with its distance to the class of weakly compact operators.
Let $\|L\|_w$ stand for this distance whenever $L$ denotes a bounded operator acting on $\BMOA$. 
Recall that $L$ fixes a copy of $c_0$ if it is bounded below on a closed subspace isomorphic to $c_0$.
Let $\norm{L}_{\mathrm{ss}}$ denote the distance from $L$ to the strictly singular operators on $\BMOA$. We use the convention that an operator is completely continuous if it maps weakly convergent sequences to norm-convergent sequences, and is unconditionally converging if it takes every weakly unconditionally Cauchy series to an unconditionally convergent series. The corresponding equivalences for weighted composition operators on $\BMOA$ and weighted $\BMOA$ spaces were studied in \cite{LLN,Norrbo}. Here the cancellation between two distinct symbols is essential. Write $(C_\varphi-C_\psi)_0=(C_\varphi-C_\psi)|_{\VMOA}:\VMOA\to\BMOA$, and let $\norm{(C_\varphi-C_\psi)_0}_e$ be its distance to the compact operators from $\VMOA$ into $\BMOA$.

\begin{theorem} \label{cor:weak}
There exists a constant $C>0$ such that  
\[
 \mathfrak m(C_\varphi-C_\psi)\le\norm{C_\varphi-C_\psi}_w \le\norm{C_\varphi-C_\psi}_e\le C\mathfrak m(C_\varphi-C_\psi).
\]
Moreover,
{\[
 \mathfrak m(C_\varphi-C_\psi)\le\norm{C_\varphi-C_\psi}_{\mathrm{ss}}\le\norm{C_\varphi-C_\psi}_e,\qquad
 \mathfrak m(C_\varphi-C_\psi)\le\norm{(C_\varphi-C_\psi)_0}_e\le\norm{C_\varphi-C_\psi}_e.
\]
}
If $C_\varphi-C_\psi$ is noncompact, it fixes a copy of $c_0$ contained in $\VMOA$. In particular, compactness, weak compactness, strict singularity, complete continuity and unconditional convergence of $C_\varphi-C_\psi$ are equivalent.
Compactness of $(C_\varphi-C_\psi)_0$ is also equivalent to these properties.
\end{theorem}

The proof of Theorem~\ref{thm:main} is completed in Section~\ref{sec:completion}, where the main task is to establish the upper estimate
$\norm{C_\varphi-C_\psi}_e\lesssim\mathfrak m(C_\varphi-C_\psi)$. The proof relies on two estimates involving M\"obius transformations.
The first (Lemma~\ref{lem:detect}), together with the John--Nirenberg inequality, gives exponential
bounds for the harmonic measure of sets on which $\varphi^*$ and $\psi^*$ are pseudohyperbolically separated.
The second (Lemma~\ref{lem:two}) gives an upper bound for $\rho(\varphi(a),\psi(a))
\norm{\sigma_{\varphi(a)}\circ\varphi\circ\sigma_a}_2$ in terms of the oscillations of two M\"obius differences.
The proof of Theorem~\ref{cor:weak}, given in Section~\ref{sec:completion}, uses the $c_0$-subsequence theorem in
\cite[Proposition~6]{LNST}.

As an application of Theorem~\ref{thm:main}, we characterize compactness of $C_\varphi-C_\psi $   by pointwise estimates
on the Nevanlinna counting function of
\(
 ((C_\varphi-C_\psi)\sigma_c)\circ\sigma_a-((C_\varphi-C_\psi)\sigma_c)(a).
\)
This provides a counterpart for differences of the counting function criterion for single composition operators due to Smith \cite{WS,LNST}.
In Section~\ref{sec:examples}, we apply Theorem~\ref{thm:main} to the polynomial symbols $\varphi(z)=(1+z)/2$ and
$\psi_k(z)=\varphi(z)-\varepsilon(1-z)^k$, where $k=2,3$ and $0<\varepsilon\le1/32$.
Although the three induced composition operators have essential norm one, $\norm{C_\varphi-C_{\psi_2}}_e\asymp\varepsilon$,
whereas $C_\varphi-C_{\psi_3}$ is compact.

Throughout the paper, unless otherwise indicated, all implicit comparison constants are absolute.

\section{Preliminaries  }\label{sec:inputs}

Let $\rho(z,w)=|z-w|/|1-\bar zw|$ be the pseudohyperbolic distance on $\D$. We extend $\rho$
to $\overline\D\times\overline\D$ by the same formula, with the convention $\rho(\xi,\xi)=0$ for $\xi\in\T$.
With this convention, $\rho$ is M\"obius invariant on $\overline\D\times\overline\D$ and continuous except at pairs $(\xi,\xi)$ with $\xi\in\T$. In particular, continuity is available at every pair with strictly positive pseudohyperbolic distance.
For $a\in\D$ and $0<s<1$, let $\Delta(a,s)=\{z\in\D:\rho(z,a)<s\}$.

Throughout, we use the notation
\[
\begin{aligned}
 d(\zeta)&=\rho(\varphi^*(\zeta),\psi^*(\zeta)),&
  r(a)&=\rho(\varphi(a),\psi(a)),\\
 D_c(z,w)&=\sigma_c(z)-\sigma_c(w),& 
 M(c)&=\norm{(C_\varphi-C_\psi)\sigma_c}_*.
\end{aligned}
\]
For $a\in\D$, let $d\omega_a=P_a\,dm$ be the harmonic measure at $a$, where
$P_a(\zeta)=(1-|a|^2)/|\zeta-a|^2$. By conformal invariance of harmonic measure, every
automorphism $\eta$ of $\D$ satisfies
\begin{equation}\label{eq:harmonic-change}
 \omega_b(\eta^{-1}(E))=\omega_{\eta(b)}(E),  \qquad b\in\D,\quad E\subset\T\ \text{measurable}.
\end{equation}
Since $(f\circ\eta)^*=f^*\circ\eta$ almost everywhere on $\T$ for $f\in H^2$, taking $\eta=\sigma_a$ and
$b=0$ in \eqref{eq:harmonic-change} gives
\begin{equation}\label{eq:harmonic-transform}
 \omega_a\{|f^*-f(a)|>h\}  =m\{|(f\circ\sigma_a)^*-f(a)|>h\},  \qquad h>0.
\end{equation}
In particular,
$$\gamma(f,a)^2=\int_\T|f^*-f(a)|^2\,d\omega_a.$$
By \eqref{eq:harmonic-change}, $\gamma(f\circ\eta,b)=\gamma(f,\eta(b))$ and hence $\norm{f\circ\eta}_*=\norm{f}_*$.

We collect below some basic estimates for $\BMOA$ that will be used throughout the paper.

\begin{lemma}\label{lem:basic-estimates}
Let $f\in\BMOA$.

\noindent
{\rm (i)} There exist absolute constants $C,\kappa_0>0$ such that
\begin{equation}\label{eq:JN-basic}
 \omega_a\{|f^*-f(a)|>t\norm{f}_*\}  \le C e^{-\kappa_0 t},  \qquad a\in\D,\quad t>0.
\end{equation}
Moreover, for $1\le p<\infty$,
\begin{equation}\label{eq:BMOA-p}
 \sup_{a\in\D}\norm{f\circ\sigma_a-f(a)}_p  \asymp_p\norm{f}_*.
\end{equation}

\noindent
{\rm (ii)} For every analytic self-map $\chi$ of $\D$, 
 \begin{equation}\label{eq:basic}
 \norm{C_\chi f}_*\le\norm{f}_*,\qquad  \norm{(C_\varphi-C_\psi)f}_*\le2\norm{f}_*.
\end{equation}

\noindent
{\rm (iii)} For $z,w\in\D$, we have
\begin{equation}\label{eq:bloch-derivative}
 (1-|z|^2)|f'(z)|\le\norm{f}_*
\end{equation}
and
\begin{equation}\label{eq:bloch-difference}
 |f(w)-f(z)|\le\norm{f}_*\,\arctanh\rho(w,z).
\end{equation}
If $f$ is analytic in a neighborhood of $\overline\D$, then \eqref{eq:bloch-difference} also holds for
$z,w\in\overline\D$ with $\rho(z,w)<1$.
\end{lemma}

\begin{proof}
For (i), \eqref{eq:JN-basic} is the conformally invariant form of the John--Nirenberg inequality \cite{JN};
see \cite[Section~4]{Girela}. The equivalence \eqref{eq:BMOA-p} is given in
\cite[Lemma~2]{LL}.

For (ii), note that $\sigma_{\chi(a)}\circ\chi\circ\sigma_a$ fixes the origin. By Littlewood's subordination
principle \cite{CowenMacCluer}, $\gamma(C_\chi f,a)\le\gamma(f,\chi(a))$, which gives \eqref{eq:basic}.

For (iii), \eqref{eq:bloch-derivative} follows from
\[
 (1-|z|^2)|f'(z)| =|(f\circ\sigma_z)'(0)| \le\norm{f\circ\sigma_z-f(z)}_2 \le\norm{f}_*.
\]
Applying \eqref{eq:bloch-derivative} to $f\circ\sigma_z$ and integrating along the segment
from $0$ to $\sigma_z(w)$, we obtain
\[
 |f(w)-f(z)| \le\norm{f}_*\int_0^{\rho(w,z)}\frac{dt}{1-t^2} =\norm{f}_*\,\arctanh\rho(w,z),
\]
which proves \eqref{eq:bloch-difference}. If $z,w\in\overline\D$ with $\rho(z,w)<1$ and
at least one of them lies on $\T$, then $z=w\in\T$. Hence the last assertion follows.
\end{proof}

In particular, point evaluations on $\BMOA$ are bounded.

\begin{lemma}\label{lem:single-symbol} 
For every analytic self-map $\chi$ of $\D$, $f\in\BMOA$, and $a\in\D$, we have
\begin{equation}\label{eq:single}
 \gamma(C_\chi f,a) \le C\norm{f}_*L_\chi(a),
\end{equation}
where $L_\chi(a) =\norm{\sigma_{\chi(a)}\circ\chi\circ\sigma_a}_2$.
\end{lemma}

\begin{proof} The quantitative Littlewood inequality \cite[Lemma~3]{LL} states that
\begin{equation}\label{eq:littlewood}
 \norm{g\circ F}_2 \le C\norm{g}_2\norm{F}_2, \qquad g(0)=F(0)=0,
\end{equation}
where $g\in H^2$ and $F$ is an analytic self-map of $\D$, and $C$ is independent of both $g$ and $F$. Take $g=f\circ\sigma_{\chi(a)}-f(\chi(a))$
and $F=\sigma_{\chi(a)}\circ\chi\circ\sigma_a$.
Then $$g(0)=F(0)=0, ~~\norm{g}_2\le\norm{f}_*, ~~\norm{F}_2=L_\chi(a),$$
 and $\norm{g\circ F}_2=\gamma(C_\chi f,a)$.
Applying \eqref{eq:littlewood} proves \eqref{eq:single}.
\end{proof}

\begin{lemma}\label{lem:boundary-tools}
The following estimates hold.
\begin{enumerate}[label=\textup{(\roman*)},
                  leftmargin=2.1em]
\item If $F$ is an analytic self-map of $\D$ with $F(0)=0$, then
\begin{equation}\label{eq:escape}
 m\{|F^*-\xi|<h\}\le4h, \qquad \xi\in\T,\quad 0<h\le1.
\end{equation}

\item Every measurable $A\subset\T$ of positive measure contains a measurable
subset $A'$ of positive measure such that 
\begin{equation}\label{eq:density}
 \omega_{t\zeta}(A)\ge c_*m(A),  \qquad \zeta\in A',\quad 0\le t<1,
\end{equation}
where $c_*=[8(1+\pi^2)]^{-1}$.
\end{enumerate}
\end{lemma}

\begin{proof} For (i), put $Q(z)=\Re\frac{1+(1-h)\bar\xi z}
{1-(1-h)\bar\xi z}$. If $z\in\overline\D$ and $|z-\xi|<h$,
then $1-(1-h)^2|z|^2\ge h$ and $|1-(1-h)\bar\xi z|\le2h$.
Thus $Q(z)\ge1/(4h)$. Since $Q\circ F$ is bounded harmonic and $F(0)=0$,
\[
 \frac{m\{|F^*-\xi|<h\}}{4h} \le\int_{\T}Q(F^*)dm=1,
\]
which proves \eqref{eq:escape}.

For (ii), \cite[Lemma~3]{LNST} gives a measurable $A'\subset A$
of positive measure such that $m(A\cap I(t\zeta))\ge m(A)(1-t)/8$
for every $\zeta\in A'$ and $0\le t<1$, where $I(t\zeta)$ is the arc centered
at $\zeta$ with normalized length $1-t$. For $\eta\in I(t\zeta)$,
$|\eta-t\zeta|^2 \le(1+\pi^2)(1-t)^2$, so $P_{t\zeta}(\eta)\ge[(1+\pi^2)(1-t)]^{-1}$.
Consequently,
\[
 \omega_{t\zeta}(A) \ge\int_{A\cap I(t\zeta)}       P_{t\zeta}dm \ge\frac{m(A)}{8(1+\pi^2)},
\]
which proves \eqref{eq:density}.
\end{proof}

For $a\in\D$, put $u=\varphi(a)$ and
\begin{equation}\label{eq:normalize}
 F=\sigma_u\circ\varphi\circ\sigma_a, \qquad G=\sigma_u\circ\psi\circ\sigma_a,
 \qquad w=G(0).
\end{equation}
Then $F(0)=0$ and $|w|=r(a)$.
At $a=a_n$, the maps in \eqref{eq:normalize} are denoted by $F_n,G_n$,
with $u_n=\varphi(a_n)$ and $w_n=G_n(0)$.

\begin{lemma}
\label{lem:normalized-JN} With $F,G,u$ as in \eqref{eq:normalize}, let $s,b\in\D$ and $c=\sigma_u(s)$.
Then, for every $h>0$,
\begin{equation}\label{eq:JN}
 \omega_b\{ |D_s(F^*,G^*)-D_s(F(b),G(b))|>h \} \le C\exp\left(-\frac{\kappa_0h}{M(c)}\right).
\end{equation}
Here and throughout, $\exp(-x/0)=0$ for $x>0$.
\end{lemma}

\begin{proof}
Since $(\sigma_s\circ\sigma_u)(c)=0$, we have $\sigma_s\circ\sigma_u
=e^{i\theta}\sigma_c$ for some $\theta\in\mathbb R$. Hence 
  $$H:=D_s(F,G)=e^{i\theta}((C_\varphi-C_\psi) \sigma_c)\circ\sigma_a,$$
and $\norm{H}_*=M(c)$ by M\"obius invariance. For $M(c)>0$, applying \eqref{eq:JN-basic}
to $H$ at $b$ proves \eqref{eq:JN}. If $M(c)=0$, then $H$ is constant and the
measure on the left is zero. This proves the estimate in both cases.
\end{proof}

\begin{lemma}\label{lem:radial-approx}
For $f\in\BMOA$ and $0<\tau<1$, put $f_\tau(z)=f(\tau z)$. Then $f_\tau$ is analytic in a neighborhood
of $\overline\D$ and $\norm{f_\tau}_{\BMOA}\le\norm{f}_{\BMOA}$.
For every fixed $a\in\D$,
\begin{equation}\label{eq:radial-gamma}
 \gamma((C_\varphi-C_\psi)(f_\tau-f),a)\to0  \qquad(\tau\to1^-).
\end{equation}
Moreover, if $(f_n)$ is bounded in $\BMOA$ and converges to zero locally
uniformly, then for any $(a_n)\subset\D$ there exist $\tau_n\to1^-$ such that
$g_n(z)=f_n(\tau_nz)$ is analytic in a neighborhood of $\overline\D$,
$\norm{g_n}_{\BMOA}\le\norm{f_n}_{\BMOA}$, $g_n\to0$ locally uniformly, and
$\gamma((C_\varphi-C_\psi)(g_n-f_n),a_n)\to0$.
\end{lemma}

\begin{proof}
The norm bound follows from \eqref{eq:basic} applied to $z\mapsto\tau z$, since
$f_\tau(0)=f(0)$. As $\BMOA\subset H^2$, we have $\norm{f_\tau-f}_2\to0$.
For each fixed $a\in\D$, the composition operators $C_{\varphi\circ\sigma_a}$
and $C_{\psi\circ\sigma_a}$ are bounded on $H^2$. Since subtraction of the constant
term does not increase the $H^2$ norm,
\[
 \gamma((C_\varphi-C_\psi)(f_\tau-f),a) \le\bigl(\norm{C_{\varphi\circ\sigma_a}}_{H^2\to H^2}
       +\norm{C_{\psi\circ\sigma_a}}_{H^2\to H^2}\bigr)       \norm{f_\tau-f}_2 \longrightarrow0\qquad(\tau\to1^-).
\]

For each $n$, \eqref{eq:radial-gamma} allows us to choose $1-1/n<\tau_n<1$
such that $$\gamma((C_\varphi-C_\psi)(g_n-f_n),a_n)\le1/n,$$
where $g_n(z)=f_n(\tau_nz)$. By the first part, $g_n$ is analytic
in a neighborhood of $\overline\D$ and $\norm{g_n}_{\BMOA}\le\norm{f_n}_{\BMOA}$.
Moreover, for every $0<R<1$,
\[
 \sup_{|z|\le R}|g_n(z)| \le\sup_{|z|\le R}|f_n(z)| \longrightarrow0.
\]
This completes the proof.
\end{proof}

Set $f_c=\sigma_c-c$ for $c\in\D$. The test functions $f_c$ vanish at the origin.

\begin{lemma}\label{lem:test-bounds}
Every bounded operator $L$ on $\BMOA$ satisfies
\[
 \limsup_{n\to\infty}\norm{Lz^n}_{\BMOA} \le\norm{L}_e,\qquad \limsup_{|c|\to1^-}\norm{Lf_c}_{\BMOA} \le\norm{L}_e.
\]
Moreover,
\begin{equation}\label{eq:abel-tests}
 \limsup_{|c|\to1^-}\norm{(C_\varphi-C_\psi)f_c}_{\BMOA} \le2 E(C_\varphi-C_\psi) .
\end{equation}
\end{lemma}

\begin{proof}
We first show that both test families have norm one and converge weakly to zero in $\BMOA$.
For an inner function $I$, we have $\gamma(I,b)^2=1-|I(b)|^2$. Thus
\[
 \gamma(z^n,b)^2=1-|b|^{2n},\qquad \gamma(f_c,b)^2=1-|\sigma_c(b)|^2.
\]
Since $z^n(0)=f_c(0)=0$ for $n\ge1$, it follows that $\norm{z^n}_{\BMOA}=\norm{f_c}_{\BMOA}=1$.
Moreover, $z^n$ and $f_c$ belong to $\VMOA$ and converge to zero uniformly on compact subsets of $\D$
as $n\to\infty$ and $|c|\to1^-$, respectively. Hence both families converge weakly to zero in
$\VMOA$ and therefore in $\BMOA$; see the proof of \cite[Lemma~8]{LL}.
For every compact operator $K$ on $\BMOA$,
we thus have
\[
\begin{aligned}
 \limsup_{n\to\infty}\norm{Lz^n}_{\BMOA} &\le\norm{L-K},\\
 \limsup_{|c|\to1^-}\norm{Lf_c}_{\BMOA} &\le\norm{L-K}.
\end{aligned}
\]
Taking the infimum over all compact operators $K$ gives the first two estimates.

To prove \eqref{eq:abel-tests}, we use the power series argument in the proof of \cite[Lemma~5]{LL}.
Since $\norm{z^n}_{\BMOA}=1$ for $n\ge1$, the series
\[
 f_c=-(1-|c|^2)\sum_{n\ge1}\bar c^{\,n-1}z^n
\]
converges absolutely in $\BMOA$ for each $c\in\D$. Applying $C_\varphi-C_\psi$ gives
\begin{equation}\label{eq:abel-first}
 (C_\varphi-C_\psi)f_c=-(1-|c|^2)\sum_{n\ge1}\bar c^{\,n-1}(C_\varphi-C_\psi)z^n.
\end{equation}
For each fixed positive integer $N$, we obtain
\[
\begin{aligned}
 \norm{(C_\varphi-C_\psi)f_c}_{\BMOA} 
 &\le(1-|c|^2)\sum_{n=1}^N      |c|^{n-1}\norm{(C_\varphi-C_\psi)z^n}_{\BMOA}\\
 &\quad+(1+|c|)|c|^N      \sup_{n>N}\norm{(C_\varphi-C_\psi)z^n}_{\BMOA}.
\end{aligned}
\]
Letting $|c|\to1^-$ gives
\[
 \limsup_{|c|\to1^-}\norm{(C_\varphi-C_\psi)f_c}_{\BMOA} \le2\sup_{n>N}\norm{(C_\varphi-C_\psi)z^n}_{\BMOA}.
\]
Since $(C_\varphi-C_\psi)z^n=\varphi^n-\psi^n$, letting $N\to\infty$ yields \eqref{eq:abel-tests}.
\end{proof}

The dilations $K_s f(z)=f(sz)$, $0<s<1$, are compact on $\BMOA$; see the proof of \cite[Lemma~10]{LL}. They are contractions by
\eqref{eq:basic}, applied to $\chi(z)=sz$. By \eqref{eq:bloch-difference}, $(I-K_s)f$ tends to
zero locally uniformly as $s\to1^-$, uniformly over the unit ball.

\begin{lemma}\label{lem:detect} There exists an absolute constant $C>0$ such that, for every $0<b\le\delta\le1$
and $c\in\D$, there are $N\le C\delta/b$ points $c_j\in\D$ satisfying
$\rho(c_j,c)\le1-b/(2\delta)$ and
\begin{equation}\label{eq:targettail}
 1-|c_j|^2  \le\frac{4\delta}{b}(1-|c|^2), \qquad 1\le j\le N.
\end{equation}
The centers depend only on $c,b,\delta$. Moreover, every pair $z,w\in\overline\D$ satisfying $|D_c(z,w)|\ge b$
and $\rho(z,w)\ge\delta$ also satisfies
\begin{equation}\label{eq:detect}
 \max_{1\le j\le N}|D_{c_j}(z,w)| \ge\frac{\delta}{3}.
\end{equation}
\end{lemma}

\begin{proof} Put $R=1-b/(2\delta)$. Choose points $v_1,\ldots,v_N$ successively
in $\{|v|\le R\}$, requiring each new point to have pseudohyperbolic distance at least
$1/5$ from all previously chosen points, until no further point can be added.
Since $R<1$, compactness ensures that this process terminates after finitely
many steps. Thus $\rho(v_i,v_j)\ge1/5$ for $i\ne j$, and every $v$ with $|v|\le R$ satisfies
$\rho(v,v_j)<1/5$ for some $j$. The disks $\Delta(v_j,1/12)$ are pairwise
disjoint and contained in $\Delta(0,R')$, where $R'=(R+1/12)/(1+R/12)$.
For the invariant area $d\lambda(z)=(1-|z|^2)^{-2}dA(z)$, M\"obius invariance and disjointness give
\[
\begin{aligned}
 N\lambda(\Delta(0,1/12))  =\sum_{j=1}^N\lambda(\Delta(v_j,1/12))\le\lambda(\Delta(0,R')) \le C\frac{\delta}{b},
\end{aligned}
\]
where we used $\lambda(\Delta(0,r))=r^2/(1-r^2)$ and $1-(R')^2\asymp1-R^2\asymp b/\delta$.
Thus $N\le C\delta/b$.

Set $c_j=\sigma_c(v_j)$. Then $\rho(c_j,c)=|v_j|\le R$. Moreover,
\[
\begin{aligned}
 1-|c_j|^2=(1-|c|^2)   \frac{1-|v_j|^2}{|1-\bar cv_j|^2}\le\frac{1+R}{1-R}(1-|c|^2) \le\frac{4\delta}{b}(1-|c|^2),
\end{aligned}
\]
which proves \eqref{eq:targettail}.

Now fix $z,w\in\overline\D$ satisfying $|D_c(z,w)|\ge b$ and
$\rho(z,w)\ge\delta$.
Put $Z=\sigma_c(z)$,
$W=\sigma_c(w)$, and
$\ell=|Z-W|$.
Then $\ell\ge b$ and
$\rho(Z,W)\ge\delta$.
We first find $v\in\D$ with $|v|\le R$
and $|D_v(Z,W)|\ge2\delta/3$.
If $\ell\ge\delta$, take $v=0$.
Otherwise, put $q=1-\ell/(2\delta)$
and $v=qZ$. Then $|v|\le q\le R$,
while $\rho(Z,W)\ge\delta$ gives
\[
 |1-q\bar ZW|
 \le|1-\bar ZW|+(1-q)|Z||W|
 \le\frac{3\ell}{2\delta}.
\]
Since $(1-q^2|Z|^2)/(1-q|Z|^2)\ge1$,
the M\"obius difference formula yields
\[
 |D_v(Z,W)|
 =\frac{1-q^2|Z|^2}{1-q|Z|^2}
  \frac{\ell}{|1-q\bar ZW|}
 \ge\frac{2\delta}{3}.
\]

Choose $j$ with $\rho(v,v_j)<1/5$,
and put $\alpha=\sigma_v(v_j)$,
$U=\sigma_v(Z)$, and $V=\sigma_v(W)$.
Since $(\sigma_{v_j}\circ\sigma_v)(\alpha)=0$,
we have $\sigma_{v_j}\circ\sigma_v
=e^{i\theta}\sigma_\alpha$ for some $\theta\in\mathbb R$.
Thus $|D_{v_j}(Z,W)|=|D_\alpha(U,V)|$.
As $|\alpha|=\rho(v,v_j)<1/5$,
\[
\begin{aligned}
 |D_{v_j}(Z,W)|
 &=\frac{(1-|\alpha|^2)|U-V|}
 {|1-\bar\alpha U|\,|1-\bar\alpha V|}\\
 &\ge\frac{1-|\alpha|}{1+|\alpha|}
       |D_v(Z,W)|\ge\frac{4\delta}{9}>\frac{\delta}{3}.
\end{aligned}
\]
Since $\sigma_{c_j}\circ\sigma_c$
and $\sigma_{v_j}$ are disk automorphisms
vanishing at $v_j$, they differ by a
rotation. Hence
$|D_{c_j}(z,w)|=|D_{v_j}(Z,W)|$,
which proves \eqref{eq:detect}.
\end{proof}

\begin{lemma}\label{lem:two}
Let $F,G:\D\to\D$ be analytic, $F(0)=0$, $G(0)=w$, and put
$e_0=G-F-w$ and $e_1=D_{1/2}(F,G)-D_{1/2}(0,w)$.
\begin{enumerate}[label=\textup{(\roman*)},leftmargin=2.2em]
\item In $\D$ and for boundary values,
\begin{equation}\label{eq:two}
 |w||F|\le4|e_0|+6|e_1|.
\end{equation}
\item For $F_n,G_n,w_n$ as in \eqref{eq:normalize} at $a_n$,
let $e_{j,n}$ be $e_j$ with $(F,G,w)=(F_n,G_n,w_n)$, $j=0,1$.
If $|\varphi(a_n)|\to1^-$, then
\begin{equation}\label{eq:twoL2}
 \limsup_n\norm{e_{j,n}}_2\le\mathfrak m(C_\varphi-C_\psi)\quad(j=0,1),\qquad
 \limsup_n r(a_n)\norm{F_n}_2\le10\,\mathfrak m(C_\varphi-C_\psi).
\end{equation}
\item If also $r(a_n)\to r>0$, then
\begin{equation}\label{eq:Ftail}
 \limsup_n m\{|F_n^*|>s\}\le C\exp(-crs/\mathfrak m(C_\varphi-C_\psi)),\qquad s>0 .
\end{equation}
\end{enumerate}
\end{lemma}

\begin{proof}
For (i), put $t=1/2$ and
$N=(1-tF)(1-tG)$.
Since
$D_t(F,G)=(1-t^2)(G-F)/N$ and
$D_t(0,w)=(1-t^2)w/(1-tw)$,
we obtain
\[
\begin{aligned}
 \frac{1-tw}{1-t^2}Ne_1
 &=(1-tw)(G-F)-wN=e_0+twF(2-tG).
\end{aligned}
\]
Since $|2-tG|\ge3/2$, $|N|\le9/4$,
and $|1-tw|\le3/2$, we obtain
$(3/4)|wF|\le|e_0|+(9/2)|e_1|$,
which proves \eqref{eq:two}.
Taking radial limits gives the
boundary estimate.

For (ii), put $u_n=\varphi(a_n)$.
By \eqref{eq:normalize},
$e_{0,n}(0)=e_{1,n}(0)=0$, and
\[
 e_{0,n}=((C_\varphi-C_\psi)\sigma_{u_n})(a_n)
       -((C_\varphi-C_\psi)\sigma_{u_n})\circ\sigma_{a_n}.
\]
Since
$\sigma_{1/2}\circ\sigma_{u_n}
=e^{i\theta_n}\sigma_{\sigma_{u_n}(1/2)}$
for some $\theta_n\in\mathbb R$,
M\"obius invariance gives
\[
 \norm{e_{0,n}}_*=M(u_n),\qquad
 \norm{e_{1,n}}_*
 =M(\sigma_{u_n}(1/2)).
\]
Since $|u_n|\to1^-$ and
$1-|\sigma_{u_n}(1/2)|^2
\le3(1-|u_n|^2)$,
we have $|\sigma_{u_n}(1/2)|\to1^-$.
As $e_{j,n}(0)=0$, we have
$\norm{e_{j,n}}_2\le\norm{e_{j,n}}_*$,
and hence
$\limsup_n\norm{e_{j,n}}_2
\le\mathfrak m(C_\varphi-C_\psi)$ for $j=0,1$.
Taking $L^2$ norms in \eqref{eq:two}
gives
\[
 r(a_n)\norm{F_n}_2 \le4\norm{e_{0,n}}_2+      6\norm{e_{1,n}}_2,
\]
which proves \eqref{eq:twoL2}.

For (iii), put $r_n=r(a_n)$ and fix $s>0$. Since $r_n\to r>0$,
\eqref{eq:two} gives, for all sufficiently large $n$,
\[
 \{|F_n^*|>s\} \subset\bigcup_{j=0}^1 \{|e_{j,n}^*|>r_ns/16\}.
\]
For every $\varepsilon>0$, the seminorm identities in the proof of (ii) give
$\norm{e_{j,n}}_*
\le\mathfrak m(C_\varphi-C_\psi)+\varepsilon$
for $j=0,1$ and all sufficiently
large $n$.
Since $e_{j,n}(0)=0$,
applying \eqref{eq:JN-basic} at zero
to $e_{j,n}$, $j=0,1$, and using
the union bound, we obtain
\[
 m\{|F_n^*|>s\}
 \le C\exp\left(
 -\frac{cr_ns}{\mathfrak m(C_\varphi-C_\psi)+\varepsilon}
 \right).
\]
Taking the upper limit as
$n\to\infty$ and then letting
$\varepsilon\to0^+$ proves
\eqref{eq:Ftail}.
\end{proof}

\begin{proposition}\label{prop:levels}
Suppose $|\varphi(a_n)|\to1^-$ and $\limsup_n r(a_n)\le\delta/96$
for some $0<\delta<1$. Then
\begin{equation}\label{eq:level}
 \limsup_n\omega_{a_n}\{d\ge\delta\}
 \le C\exp(-c\delta/\mathfrak m(C_\varphi-C_\psi)).
\end{equation}
\end{proposition}

\begin{proof}
Put $u_n=\varphi(a_n)$ and
\[
 F_n=\sigma_{u_n}\circ\varphi\circ\sigma_{a_n},
 \qquad
 G_n=\sigma_{u_n}\circ\psi\circ\sigma_{a_n}.
\]
Set $d_n=\rho(F_n^*,G_n^*)$. By M\"obius invariance,
$d_n=d\circ\sigma_{a_n}$, and hence
\eqref{eq:harmonic-change} gives
\[
 m\{d_n\ge\delta\}
 =\omega_{a_n}\{d\ge\delta\}.
\]
 
  Let $L=\limsup_n m\{d_n\ge\delta\}$.
We may assume that $L>0$.
Fix $0<p<L$ and pass to a subsequence such that
$m\{d_n\ge\delta\}\ge p$.
Since $|u_n|\to1^-$, we may also assume that
$u_n\ne0$. Put $\xi_n=u_n/|u_n|$ and $\kappa=p/8$.
Since $F_n(0)=0$, \eqref{eq:escape} gives
$m\{|F_n^*-\xi_n|<\kappa\}\le4\kappa=p/2$.
Thus the set
\[
 A_n=\{d_n\ge\delta,\ |F_n^*-\xi_n|\ge\kappa\}
\]
satisfies $m(A_n)\ge p/2$.

  Put $q=c_*p/2$ and $\beta=\delta/48$.
We first show that, for all sufficiently large $n$,
there exists $b_n\in\D$ such that
\begin{equation}\label{eq:levels-stopping}
 \rho(F_n(b_n),G_n(b_n))=\beta,
 \qquad \omega_{b_n}(A_n)\ge q.
\end{equation}
By \eqref{eq:density}, we may choose $\zeta_n\in A_n$
where the radial limits of $F_n$ and $G_n$ exist and
\[
 \omega_{t\zeta_n}(A_n)\ge c_*m(A_n)\ge q,
 \qquad 0\le t<1.
\]
Since $\limsup_n r(a_n)\le\delta/96<\beta$,
for all sufficiently large $n$ we have
$\rho(F_n(0),G_n(0))=r(a_n)<\beta$.
On the other hand, $d_n(\zeta_n)\ge\delta$,
so $\rho$ is continuous at the pair
$(F_n^*(\zeta_n),G_n^*(\zeta_n))$. Hence
\[
 \lim_{t\to1^-}
 \rho(F_n(t\zeta_n),G_n(t\zeta_n))
 =d_n(\zeta_n)\ge\delta>\beta.
\]
By continuity, there exists $s_n\in(0,1)$ such that
$\rho(F_n(s_n\zeta_n),G_n(s_n\zeta_n))=\beta$.
Taking $b_n=s_n\zeta_n$ gives
\eqref{eq:levels-stopping}.

  Write $X_n=F_n(b_n)$, $Y_n=G_n(b_n)$ and
$\mu_n=\omega_{b_n}$.
We next show that the test parameter
$c_n=\sigma_{u_n}(X_n)$ satisfies $|c_n|\to1^-$.
By \eqref{eq:levels-stopping}, $\mu_n(A_n)\ge q$.
Since $|F_n^*-\xi_n|\ge\kappa$ on $A_n$,
the Poisson identity $\int_\T F_n^*\,d\mu_n=X_n$
and $|F_n^*|\le1$ give
\[
 q\kappa^2
 \le\int_\T|F_n^*-\xi_n|^2\,d\mu_n
 \le2(1-\Re(\bar\xi_nX_n)).
\]
Since $u_n=|u_n|\xi_n$ and $|u_n|\to1^-$,
for all sufficiently large $n$ we have
\[
\begin{aligned}
 |1-\bar u_nX_n|
 \ge1-\Re(\bar u_nX_n)\ge|u_n|(1-\Re(\bar\xi_nX_n))
 \ge q\kappa^2/4.
\end{aligned}
\]
Consequently,
\begin{equation}\label{eq:levels-anchor}
\begin{aligned}
 1-|c_n|^2 &=\frac{(1-|u_n|^2)(1-|X_n|^2)}
         {|1-\bar u_nX_n|^2} \le\frac{16(1-|u_n|^2)}{q^2\kappa^4}
 \longrightarrow0.
\end{aligned}
\end{equation}
Here $p$ is held fixed while $n\to\infty$; hence $q$ and $\kappa$ are fixed positive numbers. No estimate uniform in $p$ is required for this convergence.

For $s\in\D$, put
$Z_{n,s}=D_s(F_n^*,G_n^*)-D_s(X_n,Y_n)$.
We now show that $A_n$ can be covered by an absolute
number of level sets of these centered differences,
with the corresponding test parameters approaching
$\T$. Put $B_n=\{|Z_{n,X_n}|>\beta/2\}$.
Since $\rho(X_n,Y_n)=\beta$ by
\eqref{eq:levels-stopping}, we have
$|D_{X_n}(X_n,Y_n)|=\beta$. Thus
\[
 |D_{X_n}(F_n^*,G_n^*)|
 \ge\beta/2=\delta/96
 \quad\text{on }A_n\setminus B_n.
\]
Applying Lemma~\ref{lem:detect} with initial center
$X_n$ and $b=\delta/96$, we obtain $N_n\le C$
centers $s_{n,1},\ldots,s_{n,N_n}$, independent of
the boundary point, such that
\[
 \max_{1\le j\le N_n}
 |D_{s_{n,j}}(F_n^*,G_n^*)|
 \ge\delta/3
 \quad\text{on }A_n\setminus B_n.
\]
For every $s\in\D$,
\[
 |D_s(X_n,Y_n)|
 \le2\rho(X_n,Y_n)=\delta/24.
\]
Hence $\max_j|Z_{n,s_{n,j}}|
\ge7\delta/24>\delta/4$ on $A_n\setminus B_n$,
and therefore
\begin{equation}\label{eq:levels-cover}
 A_n\subset B_n\cup
 \bigcup_{j=1}^{N_n}
 \{|Z_{n,s_{n,j}}|>\delta/4\}.
\end{equation}
Put $c_{n,j}=\sigma_{u_n}(s_{n,j})$.
Lemma~\ref{lem:detect} and M\"obius invariance give
\[
 \rho(c_{n,j},c_n)
 =\rho(s_{n,j},X_n)\le191/192.
\]
It follows that
\[
 \frac{1-|c_{n,j}|^2}{1-|c_n|^2}
 \le\frac{1+\rho(c_{n,j},c_n)}
          {1-\rho(c_{n,j},c_n)}
 \le383.
\]
By \eqref{eq:levels-anchor},
\begin{equation}\label{eq:levels-centers}
 \max_{1\le j\le N_n}(1-|c_{n,j}|^2)
 \le384(1-|c_n|^2)\longrightarrow0.
\end{equation}

  We finally estimate $\mu_n(A_n)$ by applying
\eqref{eq:JN} to the level sets in
\eqref{eq:levels-cover}.
Fix $\varepsilon>0$. By \eqref{eq:levels-anchor}
and \eqref{eq:levels-centers}, the definition of
$\mathfrak m(C_\varphi-C_\psi)$ gives
\[
 M(c_n),\,M(c_{n,j})
 \le\mathfrak m(C_\varphi-C_\psi)+\varepsilon,
 \qquad 1\le j\le N_n,
\]
for all sufficiently large $n$.
Applying \eqref{eq:JN} with respect to $\mu_n$,
first with $s=X_n$ and $h=\delta/96$,
and then with $s=s_{n,j}$ and $h=\delta/4$,
we obtain
\[
\begin{aligned}
 \mu_n(B_n)
 &\le C\exp\left(
 -\frac{c\delta}{\mathfrak m(C_\varphi-C_\psi)+\varepsilon}
 \right),\\
 \mu_n\{|Z_{n,s_{n,j}}|>\delta/4\}
 &\le C\exp\left(
 -\frac{c\delta}{\mathfrak m(C_\varphi-C_\psi)+\varepsilon}
 \right).
\end{aligned}
\]
Since $N_n$ is bounded by an absolute constant,
\eqref{eq:levels-stopping} and
\eqref{eq:levels-cover} give
\[
\begin{aligned}
 q\le\mu_n(A_n)
 &\le\mu_n(B_n)+
 \sum_{j=1}^{N_n}
 \mu_n\{|Z_{n,s_{n,j}}|>\delta/4\}\\
 &\le C\exp\left(
 -\frac{c\delta}{\mathfrak m(C_\varphi-C_\psi)+\varepsilon}
 \right).
\end{aligned}
\]
Recalling that $q=c_*p/2$ and that the constants
$C,c>0$ are independent of $p$, $\delta$ and
$\varepsilon$, we let $p\to L^-$ and then
$\varepsilon\to0^+$ to obtain \eqref{eq:level}.
\end{proof}

\begin{corollary}\label{cor:near}
If $|\varphi(a_n)|\to1^-$ and $r(a_n)\to0$, then
$$\limsup\limits_n\sup\limits_{\norm{f}_{\BMOA}\le1}
\gamma((C_\varphi-C_\psi)f,a_n)\le C\mathfrak m(C_\varphi-C_\psi).$$
\end{corollary}

\begin{proof} Put $d_n=\rho(F_n^*,G_n^*)$, $r_n=r(a_n)$, and $E_n=\{d_n\le1/2\}$.
Since $r_n\to0$, Proposition~\ref{prop:levels}
and $m\{d_n\ge t\}=\omega_{a_n}\{d\ge t\}$ give
\[
 \limsup_n m\{d_n\ge t\} \le C e^{-ct/\mathfrak m(C_\varphi-C_\psi)}, \qquad 0<t<1.
\]
Since $0\le d_n\le1$, we have
$$\int d_n^2\,dm =\int_0^1 2t\,m\{d_n\ge t\}\,dt.$$
As $2t\,m\{d_n\ge t\}\le2t$, reverse Fatou's lemma gives
\[
\begin{aligned}
 \limsup_n\int d_n^2\,dm  &\le\int_0^1 2t   \limsup_n m\{d_n\ge t\}\,dt\\
 &\le C\int_0^1   t e^{-ct/\mathfrak m(C_\varphi-C_\psi)}\,dt
 \le C\mathfrak m(C_\varphi-C_\psi)^2.
\end{aligned}
\]
Taking $t=1/2$ also gives
\[
 \limsup_n m(E_n^c)^{1/2} \le C e^{-c/\mathfrak m(C_\varphi-C_\psi)}
 \le C\mathfrak m(C_\varphi-C_\psi)^2.
\]
The estimates remain valid when $\mathfrak m(C_\varphi-C_\psi)=0$, with the
exponential terms interpreted as zero.

For $\norm{f}_{\BMOA}\le1$ and $0<\tau<1$, put $h=f_\tau$ and
$$Y=[((C_\varphi-C_\psi)h)\circ\sigma_{a_n}]^*-((C_\varphi-C_\psi)h)(a_n).$$
Since $\norm{h}_{\BMOA}\le1$ and $r_n\to0$, \eqref{eq:bloch-difference} gives
$|Y|\le C(d_n+r_n)$ on $E_n$ for all sufficiently large $n$. By \eqref{eq:BMOA-p} with $p=4$ and
$\norm{(C_\varphi-C_\psi)h}_*\le2\norm{h}_*\le2$, we have $\norm{Y}_4\le C$.
By Cauchy--Schwarz,
\[
\begin{aligned}
 \gamma((C_\varphi-C_\psi)h,a_n)^2 &=\int_\T|Y|^2\,dm\\ 
  &\le C\left( \int_\T d_n^2\,dm+r_n^2+ m(E_n^c)^{1/2}\right).
\end{aligned}
\]
The bound is uniform in $f$ and $\tau$. For each fixed $n$ and $f$,
\eqref{eq:radial-gamma} allows $\tau\to1^-$, so the same estimate
holds with $(C_\varphi-C_\psi)f$ in place of $(C_\varphi-C_\psi)h$.
Taking the supremum over $\norm{f}_{\BMOA}\le1$ and then the upper limit as $n\to\infty$
proves the assertion.
\end{proof}

\begin{lemma}\label{lem:local-cancellation}
Fix $K\ge1$. Let $g\in\BMOA$ be continuous on $\overline\D$, with $g(0)=0$ and $\norm{g}_*\le1$.
Suppose $w\in\D$, $0<r=|w|\le(32K)^{-1}$, and $z_1,z_2\in\overline\D$ satisfy $\rho(z_1,z_2)\le2Kr$. Then, with $e=z_2-z_1-w$,
\begin{equation}\label{eq:localcancel-general}
 |g(z_1)-g(z_2)+g(w)|\le C_K\bigl(|e|+r|z_1|\bigr),
\end{equation}
where $C_K$ depends only on $K$.
\end{lemma}

\begin{proof}
Put $Y=g(z_1)-g(z_2)+g(w)$. The estimate \eqref{eq:bloch-difference} extends to this $g$ on $\overline\D$ whenever $\rho(z_1,z_2)<1$, since such a pair either lies in $\D$ or consists of equal boundary points. As $\rho(z_1,z_2)\le2Kr\le1/16$, it gives $|Y|\le C_Kr$. Hence \eqref{eq:localcancel-general} holds if $|e|>r/2$.

Suppose $|e|\le r/2$. Then $r/2\le|z_1-z_2|\le3r/2$, so
\[
 |1-\bar z_1z_2|
 =\frac{|z_1-z_2|}{\rho(z_1,z_2)}\ge\frac1{4K}.
\]
For $j=1,2$, $|1-\bar z_1z_2|\le1-|z_j|^2+|z_1-z_2|$. Therefore
\[
 1-|z_j|^2\ge\frac1{4K}-\frac{3r}{2}
 \ge\frac1{8K}.
\]
Thus $z_1,z_2,w$ belong to the fixed disk of radius $R_K=\sqrt{1-(8K)^{-1}}$.
By \eqref{eq:bloch-derivative} and Cauchy's estimate on the larger disk of radius $(1+R_K)/2$,
\begin{equation}\label{eq:local-derivatives}
 \sup_{|z|\le R_K}\bigl(|g'(z)|+|g''(z)|\bigr)\le C_K.
\end{equation}
Put $z(t)=z_1+t(z_2-z_1)$ for $0\le t\le1$. Since $z_2-z_1=w+e$, we have
\[
 Y=-e\int_0^1g'(z(t))\,dt
   +w\int_0^1\bigl(g'(tw)-g'(z(t))\bigr)\,dt.
\]
By \eqref{eq:local-derivatives}, the second integrand has modulus at most
$C_K|z(t)-tw|\le C_K(|z_1|+|e|)$. Consequently,
\[
 |Y|\le C_K\bigl(|e|+r(|z_1|+|e|)\bigr)
 \le C_K'\bigl(|e|+r|z_1|\bigr),
\]
as required.
\end{proof}

\begin{proposition}\label{prop:both}
If $|\varphi(a_n)|,|\psi(a_n)|\to1^-$, then
\begin{equation}\label{eq:both}
 \limsup_n\sup_{\norm{f}_{\BMOA}\le1}\gamma((C_\varphi-C_\psi)f,a_n)\le C\mathfrak m(C_\varphi-C_\psi).
\end{equation}
\end{proposition}

\begin{proof} Passing to a subsequence, we may assume that
\(\sup\limits_{\norm{f}_{\BMOA}\le1} \gamma((C_\varphi-C_\psi)f,a_n)\)
converges to the upper limit in \eqref{eq:both} and that $r_n=r(a_n)\to r\in[0,1]$.
Put $K=192$ and $r_*=(64K)^{-1}$. We consider the cases $r\ge r_*$, $r=0$, and $0<r<r_*$.
The last case requires a separate cancellation argument: dividing the product bound \eqref{eq:twoL2} by $r$ would give a constant that is not uniform as $r\to0$.

\emph{The case $r\ge r_*$.} Since $|\varphi(a_n)|\to1^-$ and $|\psi(a_n)|\to1^-$, applying
\eqref{eq:twoL2} to $(\varphi,\psi)$ and $(\psi,\varphi)$, respectively, gives
\[
 \limsup_n r_n L_\varphi(a_n)  \le10\mathfrak m(C_\varphi-C_\psi),\qquad
 \limsup_n r_n L_\psi(a_n) \le10\mathfrak m(C_\varphi-C_\psi).
\]
Here $L_\chi(a)
=\norm{\sigma_{\chi(a)}\circ\chi\circ\sigma_a}_2$.
Consequently,
\[
 \limsup_n r_n \bigl(L_\varphi(a_n)+L_\psi(a_n)\bigr) \le20\mathfrak m(C_\varphi-C_\psi).
\]
For large $n$, $r_n\ge r_*/2$. The triangle inequality and
\eqref{eq:single} therefore give
\[
 \sup_{\norm{f}_{\BMOA}\le1}\gamma((C_\varphi-C_\psi)f,a_n) \le C\bigl(L_\varphi(a_n)+L_\psi(a_n)\bigr)
 \le\frac{2C}{r_*}\,r_n\bigl(L_\varphi(a_n)+L_\psi(a_n)\bigr).
\]
The number $r_*$ is fixed, so taking the upper limit proves
\eqref{eq:both} in this case.

\emph{The case $r=0$.} Here $|\varphi(a_n)|\to1^-$ and $r_n\to0$. Corollary~\ref{cor:near} applies directly.

\emph{The case $0<r<r_*$.} Put $u_n=\varphi(a_n)$ and
\[
 F_n=\sigma_{u_n}\circ\varphi\circ\sigma_{a_n},  \qquad G_n=\sigma_{u_n}\circ\psi\circ\sigma_{a_n},
 \qquad
 w_n=G_n(0).
\]
Then $|w_n|=r_n$. Set $d_n=\rho(F_n^*,G_n^*)$ and $e_{0,n}=G_n-F_n-w_n$.
Since $r_n\to r>0$, we have $r/2\le r_n\le2r$ for all sufficiently large $n$.
Put $\delta_r=Kr<1/64$.

For $\norm{f}_{\BMOA}\le1$ and $0<\tau<1$, put $h=f_\tau$ and $g=h\circ\sigma_{u_n}-h(u_n)$.
Then $g(0)=0$, $\norm{g}_*\le1$, and
\[
\begin{aligned}
 Y&=[((C_\varphi-C_\psi)h)\circ\sigma_{a_n}]^*-((C_\varphi-C_\psi)h)(a_n)\\
  &=g(F_n^*)-g(G_n^*)+g(w_n).
\end{aligned}
\]
Since $h=f_\tau$, the function $g$ is continuous on $\overline\D$. We estimate $\int_\T|Y|^2\,dm$ separately on
$\{d_n>\delta_r\}$ and $\{d_n\le\delta_r\}$.

We first estimate the integral over $\{d_n>\delta_r\}$. For $\delta_r\le t<1$, we have
$\limsup_n r_n=r\le t/192<t/96$.
Hence Proposition~\ref{prop:levels} gives
\[
 \limsup_n m\{d_n>t\} \le C\exp(-ct/\mathfrak m(C_\varphi-C_\psi)),
\]
which implies that 
\[
 \int_{\{d_n>\delta_r\}}d_n^2dm =\delta_r^2m\{d_n>\delta_r\}  +\int_{\delta_r}^1 2t\,m\{d_n>t\}dt.
\]
Since $2t\,m\{d_n>t\}\le2t$, the reverse Fatou
lemma yields
\begin{equation}\label{eq:highsmall}
\begin{aligned}
 \limsup_n\int_{\{d_n>\delta_r\}}d_n^2dm
 &\le C\left(
 \delta_r^2e^{-c\delta_r/\mathfrak m(C_\varphi-C_\psi)}
 +\int_{\delta_r}^1
 t e^{-ct/\mathfrak m(C_\varphi-C_\psi)}dt\right)\\
 &\le C\mathfrak m(C_\varphi-C_\psi)^2.
\end{aligned}
\end{equation}
The last inequality follows from $y^2e^{-cy}\le C$
for $y>0$ and integration over $(0,\infty)$.
If $\mathfrak m(C_\varphi-C_\psi)=0$, both terms vanish by
Proposition~\ref{prop:levels}.

On $\{\delta_r<d_n\le1/2\}$, it follows from
\eqref{eq:bloch-difference} and $r_n\le2\delta_r/K$
that $|Y|\le C(d_n+r_n)\le Cd_n$.
By \eqref{eq:BMOA-p} with $p=4$ and
$\norm{Th}_*\le2$, we have $\norm{Y}_4\le C$.
Applying Cauchy--Schwarz on $\{d_n>1/2\}$ gives
\begin{equation}\label{eq:high-Y}
 \int_{\{d_n>\delta_r\}}|Y|^2dm
 \le C\left(
 \int_{\{d_n>\delta_r\}}d_n^2dm
 +m\{d_n>1/2\}^{1/2}\right).
\end{equation}
Moreover, Proposition~\ref{prop:levels} with
$\delta=1/2$ gives
\begin{equation}\label{eq:high-tail}
 \limsup_n m\{d_n>1/2\}^{1/2}
 \le Ce^{-c/\mathfrak m(C_\varphi-C_\psi)}
 \le C\mathfrak m(C_\varphi-C_\psi)^2.
\end{equation}

On $\{d_n\le\delta_r\}$, we have $d_n\le2Kr_n$ and $0<r_n\le2r_*=(32K)^{-1}$ for all sufficiently large $n$.
Applying Lemma~\ref{lem:local-cancellation} with $z_1=F_n^*$, $z_2=G_n^*$, $w=w_n$, $r=r_n$ and $e=e_{0,n}^*$, we obtain
\begin{equation}\label{eq:localcancel}
 |Y|\le C\bigl(|e_{0,n}^*|+r_n|F_n^*|\bigr),
\end{equation}
where the constant is absolute since $K=192$ is fixed.
Squaring and integrating \eqref{eq:localcancel},
we obtain
\begin{equation}\label{eq:low-Y}
 \int_{\{d_n\le\delta_r\}}|Y|^2\,dm
 \le C\left(\norm{e_{0,n}}_2^2
          +r_n^2\norm{F_n}_2^2\right).
\end{equation}

Combining \eqref{eq:high-Y} and \eqref{eq:low-Y},
we obtain
\[
\begin{aligned}
 \gamma((C_\varphi-C_\psi)h,a_n)^2
 \le C\bigg(
 \int_{\{d_n>\delta_r\}}d_n^2\,dm
 +m\{d_n>1/2\}^{1/2}+\norm{e_{0,n}}_2^2
 +r_n^2\norm{F_n}_2^2\bigg).
\end{aligned}
\]
The right-hand side is independent of $f$ and $\tau$.
Letting $\tau\to1^-$ by \eqref{eq:radial-gamma}
and taking the supremum over $\norm{f}_{\BMOA}\le1$,
we obtain from \eqref{eq:highsmall},
\eqref{eq:high-tail} and \eqref{eq:twoL2} that
\[
 \limsup_n\sup_{\norm{f}_{\BMOA}\le1}
 \gamma((C_\varphi-C_\psi)f,a_n)^2\le C\mathfrak m(C_\varphi-C_\psi)^2.
\]
Since $K$ and $r_*$ are fixed, the constant $C$
is independent of $r$. This proves \eqref{eq:both}
in the remaining case.
\end{proof}


\begin{proposition}\label{prop:joint}
For $0\le R<1$ and $0<\delta<1$,
\begin{equation}\label{eq:joint}
 \lim_{t\to1^-}\sup_{\substack{a\in\D\\|\varphi(a)|\le R}}
 \omega_a\{|\varphi^*|>t,\ d\ge\delta\}
 \le C\exp(-c\delta/\mathfrak m(C_\varphi-C_\psi)).
\end{equation}
We interpret the supremum over the empty set as zero.
The estimate also holds with $\psi$ in place of
$\varphi$, with the same absolute constants.
In particular, $C,c$ are independent of $R$ and $\delta$.
\end{proposition}

\begin{proof}
Put $E_t=\{|\varphi^*|>t,\ d\ge\delta\}$ and denote
the left-hand side of \eqref{eq:joint} by $L$.
Since the supremum decreases with $t$, the limit
exists. We may assume that $L>0$.
Fix $0<p<L$ and choose $t_n\to1^-$ and $a_n\in\D$
such that $|\varphi(a_n)|\le R$ and
$\omega_{a_n}(E_{t_n})\ge p$.

We first construct a sequence $(z_n)$ in $\D$ such that
\begin{equation}\label{eq:joint-mass}
 |\varphi(z_n)|=\lambda_n\to1^-,
 \qquad
 \omega_{z_n}(E_{t_n})\ge c_*p,
\end{equation}
where $\lambda_n=1-\sqrt{1-t_n}$.
This intermediate radius tends to one more slowly than $t_n$, so that $(1-t_n)/(1-\lambda_n)\to0$. It will ensure that the normalized boundary values on the selected set approach $\T$ uniformly.
Put $A_n=\sigma_{a_n}^{-1}(E_{t_n})$ and
$\Phi_n=\varphi\circ\sigma_{a_n}$.
By \eqref{eq:harmonic-change},
$m(A_n)=\omega_{a_n}(E_{t_n})\ge p$.
Applying \eqref{eq:density} to $A_n$, we may choose
$\zeta_n\in A_n$ at which the radial limit
$\Phi_n^*(\zeta_n)=\varphi^*(\sigma_{a_n}(\zeta_n))$
exists and
\[
 \omega_{s\zeta_n}(A_n)\ge c_*m(A_n)\ge c_*p,
 \qquad 0\le s<1.
\]
For all sufficiently large $n$,
\[
 |\Phi_n(0)|\le R<\lambda_n<t_n
 <|\Phi_n^*(\zeta_n)|.
\]
By continuity along the radius through $\zeta_n$,
there exists $s_n\in(0,1)$ such that
$|\Phi_n(s_n\zeta_n)|=\lambda_n$.
Put $b_n=s_n\zeta_n$ and $z_n=\sigma_{a_n}(b_n)$.
Then $|\varphi(z_n)|=\lambda_n$, and
\eqref{eq:harmonic-change} gives
\[
 \omega_{z_n}(E_{t_n})
 =\omega_{b_n}(A_n)\ge c_*p.
\]
This proves \eqref{eq:joint-mass}.

Put $B_n=\sigma_{z_n}^{-1}(E_{t_n})$ and normalize
the symbols at $z_n$ by setting
\[
 \widetilde F_n
 =\sigma_{\varphi(z_n)}\circ\varphi\circ\sigma_{z_n},
 \qquad
 \widetilde G_n
 =\sigma_{\varphi(z_n)}\circ\psi\circ\sigma_{z_n}.
\]
We next show that $|\widetilde F_n^*|\to1$
uniformly on $B_n$.
By the definition of $B_n$,
$|\varphi^*\circ\sigma_{z_n}|>t_n$ and
$d\circ\sigma_{z_n}\ge\delta$ on $B_n$.
Recall that for $u,v\in\overline\D$ with
$|u|<|v|$,
\[
 \rho(u,v)\ge\frac{|v|-|u|}{1-|u||v|}.
\]
Applying this inequality with $u=\varphi(z_n)$ and
$v=\varphi^*\circ\sigma_{z_n}$, and using
M\"obius invariance of $\rho$, we obtain
\begin{equation}\label{eq:jointF}
\begin{aligned}
 |\widetilde F_n^*|
 &\ge\frac{t_n-\lambda_n}{1-t_n\lambda_n}
 \longrightarrow1,\\
 \rho(\widetilde F_n^*,\widetilde G_n^*)
 &\ge\delta
 \qquad\text{on }B_n.
\end{aligned}
\end{equation}
The convergence in \eqref{eq:jointF} follows from
$(1-t_n)/(1-\lambda_n)=\sqrt{1-t_n}\to0$.

We now show that, along a subsequence,
\begin{equation}\label{eq:joint-tail}
 \limsup_n m(B_n)
 \le C\exp(-c\delta/\mathfrak m(C_\varphi-C_\psi)).
\end{equation}
Passing to a subsequence, we may assume that
$r(z_n)\to r\in[0,1]$.
If $r\le\delta/96$, then Proposition~\ref{prop:levels}
and the inclusion $E_{t_n}\subset\{d\ge\delta\}$ give
\[
\begin{aligned}
 \limsup_n m(B_n)
 &=\limsup_n\omega_{z_n}(E_{t_n})\\
 &\le\limsup_n\omega_{z_n}\{d\ge\delta\}\\
 &\le C\exp(-c\delta/\mathfrak m(C_\varphi-C_\psi)).
\end{aligned}
\]
If $r>\delta/96$, then by \eqref{eq:jointF},
$B_n\subset\{|\widetilde F_n^*|>1/2\}$
for all sufficiently large $n$.
It follows from \eqref{eq:Ftail} that
\[
\begin{aligned}
 \limsup_n m(B_n)
 &\le\limsup_n m\{|\widetilde F_n^*|>1/2\}\\
 &\le C\exp(-cr/\mathfrak m(C_\varphi-C_\psi))\\
 &\le C\exp(-c\delta/\mathfrak m(C_\varphi-C_\psi)),
\end{aligned}
\]
where the absolute constant $c$ may change.
This proves \eqref{eq:joint-tail}.

Combining \eqref{eq:joint-mass} and
\eqref{eq:joint-tail}, we obtain
\[
 c_*p\le\limsup_n m(B_n)
 \le C\exp(-c\delta/\mathfrak m(C_\varphi-C_\psi)).
\]
Since the constants are independent of $p$ and $R$,
letting $p\to L^-$ gives \eqref{eq:joint}.
The estimate with $\psi$ in place of $\varphi$
follows by symmetry.
\end{proof}

\section{Proof of the main theorem}\label{sec:completion}

\begin{proposition}\label{prop:localnull}
Every sequence $(f_n)$ in the unit ball of $\BMOA$
converging to zero uniformly on compact subsets of $\D$
satisfies
\begin{equation}\label{eq:localnull}
 \limsup_{n\to\infty}\norm{(C_\varphi-C_\psi)f_n}_{\BMOA}
 \le C\mathfrak m(C_\varphi-C_\psi).
\end{equation}
\end{proposition}

\begin{proof}
Since $((C_\varphi-C_\psi)f_n)(0)\to0$, it suffices to estimate
$\limsup_n\norm{(C_\varphi-C_\psi)f_n}_*$.
Passing to a subsequence realizing this upper limit,
we choose $a_n\in\D$ such that
\[
 \norm{(C_\varphi-C_\psi)f_n}_*^2\le\gamma((C_\varphi-C_\psi)f_n,a_n)^2+1/n.
\]
Put $u_n=\varphi(a_n)$ and $v_n=\psi(a_n)$.
Passing to a further subsequence, we may assume
that $|u_n|$ and $|v_n|$ have limits.
By Lemma~\ref{lem:radial-approx}, we can choose
$\tau_n\to1^-$ such that the functions
$g_n(z)=f_n(\tau_n z)$ satisfy
$\gamma((C_\varphi-C_\psi)(g_n-f_n),a_n)=o(1)$.
Then
\[
 \norm{(C_\varphi-C_\psi)f_n}_*\le\gamma((C_\varphi-C_\psi)g_n,a_n)+o(1).
\]
The functions $g_n$ belong to the unit ball of
$\BMOA$, are analytic in a neighborhood of
$\overline\D$, and converge to zero uniformly
on compact subsets of $\D$.
It therefore suffices to prove that
\begin{equation}\label{eq:localnull-gamma}
 \limsup_n\gamma((C_\varphi-C_\psi)g_n,a_n)\le C\mathfrak m(C_\varphi-C_\psi).
\end{equation}

For $0<t<1$, put
$\varepsilon_n(t)=\sup_{|z|\le t}|g_n(z)|$.
Then $\varepsilon_n(t)\to0$ for each fixed $t<1$.
Write $\Phi_n=\varphi\circ\sigma_{a_n}$,
$\Psi_n=\psi\circ\sigma_{a_n}$ and
$d_n=\rho(\Phi_n^*,\Psi_n^*)$.
If $|u_n|,|v_n|\to1^-$,
\eqref{eq:localnull-gamma} follows from
Proposition~\ref{prop:both}.

Suppose next that $|u_n|,|v_n|\le R<1$.
We estimate $\gamma((C_\varphi-C_\psi)g_n,a_n)$ using the joint
level set estimate in Proposition~\ref{prop:joint}.
For $R<t<1$, put
\[
 B_{n,t}=\{\max(|\Phi_n^*|,|\Psi_n^*|)>t\}.
\]
For $0<\delta<1$, define
\[
 Q_{R,t}(\delta)=
 \sup_{|\varphi(a)|,|\psi(a)|\le R}
 \omega_a\{\max(|\varphi^*|,|\psi^*|)>t,\ d\ge\delta\}.
\]
By \eqref{eq:harmonic-change}, we have
\begin{equation}\label{eq:localnull-level}
 m(B_{n,t}\cap\{d_n\ge\delta\})
 \le Q_{R,t}(\delta).
\end{equation}
Since $Q_{R,t}(\delta)$ decreases in both $t$
and $\delta$, the limit
$Q_R(\delta)=\lim_{t\to1^-}Q_{R,t}(\delta)$
exists, and $Q_{R,t}$ and $Q_R$ are measurable.
Applying Proposition~\ref{prop:joint} separately
to $\varphi$ and $\psi$, we obtain
\begin{equation}\label{eq:localnull-Q}
 Q_R(\delta)\le
 C\exp(-c\delta/\mathfrak m(C_\varphi-C_\psi)).
\end{equation}

Put
\[
 Y_n=g_n(\Phi_n^*)-g_n(\Psi_n^*)
       -g_n(u_n)+g_n(v_n).
\]
On $B_{n,t}^c$, we have
$|Y_n|\le4\varepsilon_n(t)$.
On $\{d_n\le1/2\}$, \eqref{eq:bloch-difference} gives
$|Y_n|\le Cd_n+2\varepsilon_n(t)$,
since $|u_n|,|v_n|\le R<t$.
By \eqref{eq:basic} and \eqref{eq:BMOA-p}
with $p=4$, we also have $\norm{Y_n}_4\le C$.
Applying Cauchy--Schwarz on
$B_{n,t}\cap\{d_n>1/2\}$, we obtain
\[
\begin{aligned}
 \gamma((C_\varphi-C_\psi)g_n,a_n)^2
 &=\int_\T|Y_n|^2\,dm\\
 &\le C\varepsilon_n(t)^2
 +C\int_{B_{n,t}\cap\{d_n\le1/2\}}d_n^2\,dm+C m(B_{n,t}\cap\{d_n>1/2\})^{1/2}.
\end{aligned}
\]
By the layer-cake formula and
\eqref{eq:localnull-level},
\[
 \int_{B_{n,t}\cap\{d_n\le1/2\}}d_n^2\,dm
 \le\int_0^{1/2}2\delta Q_{R,t}(\delta)\,d\delta.
\]
Consequently,
\[
\begin{aligned}
 \gamma((C_\varphi-C_\psi)g_n,a_n)^2
 \le C\bigg(
 \varepsilon_n(t)^2
 +\int_0^{1/2}2\delta Q_{R,t}(\delta)\,d\delta+Q_{R,t}(1/2)^{1/2}\bigg).
\end{aligned}
\]
Taking the upper limit in $n$ and then letting
$t\to1^-$, we obtain by dominated convergence, using $0\le Q_{R,t}(\delta)\le1$
\[
\begin{aligned}
 \limsup_n\gamma((C_\varphi-C_\psi)g_n,a_n)^2
 &\le C\left( \int_0^{1/2}2\delta Q_R(\delta)\,d\delta +Q_R(1/2)^{1/2}\right)\\
 &\le C\mathfrak m(C_\varphi-C_\psi)^2,
\end{aligned}
\]
where the last inequality follows from
\eqref{eq:localnull-Q} and the estimates
$\int_0^\infty\delta e^{-c\delta/x}\,d\delta
=x^2/c^2$ and $e^{-c/(4x)}\le Cx^2$ for $x>0$.
If $\mathfrak m(C_\varphi-C_\psi)=0$, both terms involving
$Q_R$ vanish.
This proves \eqref{eq:localnull-gamma} when
$|u_n|,|v_n|\le R<1$.

 It remains to consider the case where exactly one
of $|u_n|$ and $|v_n|$ tends to $1$.
By symmetry, we may assume that $|u_n|\to1^-$
and $|v_n|\le R<1$.
We shall prove that
\begin{equation}\label{eq:mixed-target}
 \limsup_n\gamma(C_\chi g_n,a_n) \le C\mathfrak m(C_\varphi-C_\psi),
 \qquad \chi\in\{\varphi,\psi\}.
\end{equation}
Put $r_n=r(a_n)$. Since
\[
 1-r_n^2= \frac{(1-|u_n|^2)(1-|v_n|^2)} {|1-\bar u_nv_n|^2},
\]
we have $r_n\to1^-$.
Put
\[
 F_n=\sigma_{u_n}\circ\Phi_n,\qquad
 G_n=\sigma_{u_n}\circ\Psi_n,\qquad
 w_n=G_n(0).
\]
Then $F_n(0)=0$, $|w_n|=r_n$ and
$d_n=\rho(F_n^*,G_n^*)$ by M\"obius invariance.
By \eqref{eq:single} and \eqref{eq:twoL2},
\begin{equation}\label{eq:mixedphi}
 \limsup_n\gamma(C_\varphi g_n,a_n)
 \le C\limsup_n\norm{F_n}_2
 \le C\mathfrak m(C_\varphi-C_\psi).
\end{equation}

To estimate $\gamma(C_\psi g_n,a_n)$, we first
show that
\begin{equation}\label{eq:mixed-psi-tail}
 \lim_{t\to1^-}\limsup_n m\{|\Psi_n^*|>t\}
 \le C\exp(-c/\mathfrak m(C_\varphi-C_\psi)).
\end{equation}
Since $G_n(0)=w_n$, we have
$$\norm{G_n-w_n}_2^2=\norm{G_n}_2^2-|w_n|^2
\le1-r_n^2.$$
For all sufficiently large $n$, $r_n>9/10$,
and hence Chebyshev's inequality gives
\[
 m\{|G_n^*|<9/10\}
 \le\frac{\norm{G_n-w_n}_2^2}{(r_n-9/10)^2}
 \le\frac{1-r_n^2}{(r_n-9/10)^2}\to0.
\]
If $|F_n^*|\le1/2$ and $|G_n^*|\ge9/10$,
then the radial lower bound for $\rho$ gives
$d_n\ge8/11>1/2$.
Thus
\begin{equation}\label{eq:mixed-set}
 \{d_n<1/2\}\subset
 \{|F_n^*|>1/2\}\cup\{|G_n^*|<9/10\}.
\end{equation}
Since $r_n\to1^-$, it follows from
\eqref{eq:Ftail} and \eqref{eq:mixed-set} that
\[
 \limsup_n m\{d_n<1/2\}
 \le C\exp(-c/\mathfrak m(C_\varphi-C_\psi)).
\]
For $R<t<1$, we have
\[
\begin{aligned}
 m\{|\Psi_n^*|>t\}
 \le m\{d_n<1/2\}+\omega_{a_n}\{|\psi^*|>t,\ d\ge1/2\}.
\end{aligned}
\]
Since $|\psi(a_n)|\le R$, the symmetric estimate
in \eqref{eq:joint} gives
\[
 \lim_{t\to1^-}\limsup_n
 \omega_{a_n}\{|\psi^*|>t,\ d\ge1/2\}
 \le C\exp(-c/\mathfrak m(C_\varphi-C_\psi)).
\]
This proves \eqref{eq:mixed-psi-tail}.

We now estimate $\gamma(C_\psi g_n,a_n)$. Put $Z_n=g_n(\Psi_n^*)-g_n(v_n)$.
By \eqref{eq:basic} and \eqref{eq:BMOA-p} with $p=4$, we have $\norm{Z_n}_4\le C$.
On $\{|\Psi_n^*|\le t\}$, $|Z_n|\le2\varepsilon_n(t)$.
It follows from Cauchy--Schwarz that
\[
\begin{aligned}
 \gamma(C_\psi g_n,a_n)^2  =\int_\T|Z_n|^2\,dm\le4\varepsilon_n(t)^2 +C m\{|\Psi_n^*|>t\}^{1/2}.
\end{aligned}
\]
Taking the upper limit in $n$ and then letting $t\to1^-$, we obtain from
\eqref{eq:mixed-psi-tail} that
\[
 \limsup_n\gamma(C_\psi g_n,a_n)^2  \le C\exp(-c/\mathfrak m(C_\varphi-C_\psi)) \le C\mathfrak m(C_\varphi-C_\psi)^2.
\]
This, together with \eqref{eq:mixedphi}, proves \eqref{eq:mixed-target}. Hence
\eqref{eq:localnull-gamma} also holds in this case.

Finally, since $$\norm{(C_\varphi-C_\psi)f_n}_*\le\gamma((C_\varphi-C_\psi)g_n,a_n)+o(1)$$ and $((C_\varphi-C_\psi)f_n)(0)\to0$,
\eqref{eq:localnull-gamma} gives \eqref{eq:localnull}.
\end{proof}

\begin{proof}[Proof of Theorem~\ref{thm:main}]
We use the compact dilation argument in \cite[proof of Lemma~10]{LL}.
Let $s_n\to1^-$ and choose $h_n$ in the unit ball of $\BMOA$ such that
$$\norm{(C_\varphi-C_\psi)(I-K_{s_n})}\le\norm{(C_\varphi-C_\psi)(I-K_{s_n})h_n}_{\BMOA}+1/n.$$
Since $K_{s_n}$ is contractive, the functions $(I-K_{s_n})h_n/2$ lie in the unit ball of $\BMOA$
and converge to zero uniformly on compact subsets of $\D$. By Proposition~\ref{prop:localnull},
\[
 \limsup_{n\to\infty}\norm{(C_\varphi-C_\psi)(I-K_{s_n})h_n}_{\BMOA} \le C\mathfrak m(C_\varphi-C_\psi).
\]
Since $(C_\varphi-C_\psi)K_s$ is compact and $(s_n)$ is arbitrary,
we obtain
\[
 \norm{C_\varphi-C_\psi}_e\le\limsup_{s\to1^-}\norm{(C_\varphi-C_\psi)(I-K_s)} \le C\mathfrak m(C_\varphi-C_\psi).
\]
Lemma~\ref{lem:test-bounds} gives $E(C_\varphi-C_\psi)   \le\norm{C_\varphi-C_\psi}_e$. Also
$(C_\varphi-C_\psi)\sigma_c=(C_\varphi-C_\psi)f_c$, and
\[
 ((C_\varphi-C_\psi)f_c)(0)=\frac{(1-|c|^2)(\psi(0)-\varphi(0))} {(1-\bar c\varphi(0))(1-\bar c\psi(0))}\longrightarrow0
 \qquad(|c|\to1^-).
\]
Thus $$\mathfrak m(C_\varphi-C_\psi)=\limsup_{|c|\to1^-}\norm{(C_\varphi-C_\psi)f_c}_{\BMOA}\le\norm{C_\varphi-C_\psi}_e,$$
and \eqref{eq:abel-tests} gives $\mathfrak m(C_\varphi-C_\psi)\le2 E(C_\varphi-C_\psi) $.
\end{proof}

\begin{proof}[Proof of   Corollary~\ref{cor:compactness}] The compact operators are norm closed, so \eqref{eq:main} yields
Corollary~\ref{cor:compactness}.
\end{proof}

\begin{proof}[Proof of Theorem~\ref{cor:weak}]
We first show that a bounded operator $A$ on $\BMOA$ fixes a copy of $c_0$ contained in $\VMOA$ if
\begin{equation}\label{eq:c0-test}
 \limsup_{|c|\to1^-}\norm{Af_c}_{\BMOA}>0.
\end{equation}
Choose a sequence $(c_n)$ in $\D$ such that $|c_n|\to1^-$ and $d_*=\inf_n\norm{Af_{c_n}}_{\BMOA}>0$.
Since $\norm{f_{c_n}}_{\BMOA}=1$ and $\norm{f_{c_n}}_2^2=1-|c_n|^2\to0$,
\cite[Proposition~6]{LNST} gives a subsequence of $(f_{c_n})$ equivalent to the unit vector basis of $c_0$.
In particular, its image under $A$ is weakly null in $\BMOA$. Arguing as in the proof of
\cite[Proposition~8]{LNST}, we apply the Bessaga--Pe\l czy\'nski selection principle to obtain
a further subsequence $(x_j)=(f_{c_{n_j}})$ such that
$(Ax_j)$ is a basic sequence in $\BMOA$. If the partial sum projections associated with
$(Ax_j)$ have norms bounded by $B$, then
\[
 d_*\max_j|\alpha_j| \le 2B\Big\|\sum_j\alpha_j Ax_j\Big\|_{\BMOA}
\]
for every finitely supported sequence $(\alpha_j)$. On the other hand, since $(x_j)$ is equivalent to
the unit vector basis of $c_0$, we have
\[
 \Big\|\sum_j\alpha_j Ax_j\Big\|_{\BMOA}  \le\norm{A}\Big\|\sum_j\alpha_j x_j\Big\|_{\BMOA}
 \lesssim\norm{A}\max_j|\alpha_j|.
\]
Thus $A$ is bounded below on the closed linear span of $(x_j)$, which is an isomorphic copy of $c_0$
contained in $\VMOA$.

We next prove that $\mathfrak m(C_\varphi-C_\psi)\le\norm{C_\varphi-C_\psi}_w$. Since a weakly compact operator cannot be bounded
below on an isomorphic copy of $c_0$, \eqref{eq:c0-test} implies that
$\norm{Wf_c}_{\BMOA}\to0$ as $|c|\to1^-$ for every weakly compact operator $W$ on $\BMOA$.
Since $(C_\varphi-C_\psi)f_c=(C_\varphi-C_\psi)\sigma_c$ and $\norm{f_c}_{\BMOA}=1$, we obtain
\[
\begin{aligned}
 \mathfrak m(C_\varphi-C_\psi) &\le\limsup_{|c|\to1^-}\norm{(C_\varphi-C_\psi)f_c}_{\BMOA}\\
 &\le\limsup_{|c|\to1^-}       \norm{(C_\varphi-C_\psi-W)f_c}_{\BMOA}\\
 &\le\norm{C_\varphi-C_\psi-W}.
\end{aligned}
\]
Taking the infimum over all weakly compact operators $W$ gives $$\mathfrak m(C_\varphi-C_\psi)\le\norm{C_\varphi-C_\psi}_w.$$
Together with \eqref{eq:main}, this yields
\[
 \mathfrak m(C_\varphi-C_\psi)\le\norm{C_\varphi-C_\psi}_w  \le\norm{C_\varphi-C_\psi}_e\lesssim\mathfrak m(C_\varphi-C_\psi).
\]

The same test argument applies to strictly singular operators. Indeed, if $S$ is strictly singular, then \eqref{eq:c0-test} cannot hold for $A=S$, and hence $\norm{Sf_c}_{\BMOA}\to0$ as $|c|\to1^-$. It follows that
\[
 \mathfrak m(C_\varphi-C_\psi)\le\limsup_{|c|\to1^-}\norm{(C_\varphi-C_\psi-S)f_c}_{\BMOA}
 \le\norm{C_\varphi-C_\psi-S}.
\]
Taking the infimum over strictly singular $S$ and using the fact that every compact operator is strictly singular, we get
\[
 \mathfrak m(C_\varphi-C_\psi)\le\norm{C_\varphi-C_\psi}_{\mathrm{ss}}\le\norm{C_\varphi-C_\psi}_e.
\]

Similarly, if $K:\VMOA\to\BMOA$ is compact, the weak convergence of $f_c$ to zero in $\VMOA$ gives $\norm{Kf_c}_{\BMOA}\to0$. Since $\norm{f_c}_{\VMOA}=\norm{f_c}_{\BMOA}=1$, we have
\[
 \mathfrak m(C_\varphi-C_\psi)\le\limsup_{|c|\to1^-}\norm{((C_\varphi-C_\psi)_0-K)f_c}_{\BMOA}
 \le\norm{(C_\varphi-C_\psi)_0-K}.
\]
Taking the infimum over such $K$ gives $$\mathfrak m(C_\varphi-C_\psi)\le\norm{(C_\varphi-C_\psi)_0}_e.$$
 Conversely, the restriction to $\VMOA$ of any compact operator on $\BMOA$ is compact from $\VMOA$ to $\BMOA$, so $$\norm{(C_\varphi-C_\psi)_0}_e\le\norm{C_\varphi-C_\psi}_e.$$ In particular, $\norm{(C_\varphi-C_\psi)_0}_e=0$ if and only if $\norm{C_\varphi-C_\psi}_e=0$.

Finally, if $C_\varphi-C_\psi$ is not compact, then $\mathfrak m(C_\varphi-C_\psi)>0$ by \eqref{eq:main}.
Hence \eqref{eq:c0-test} holds with $A=C_\varphi-C_\psi$, and $C_\varphi-C_\psi$ fixes a copy of $c_0$ contained in $\VMOA$.
In particular, $C_\varphi-C_\psi$ is neither weakly compact nor strictly singular.
Moreover, if $J:c_0\to\BMOA$ is an isomorphism onto the copy of $c_0$ on which $C_\varphi-C_\psi$ is bounded below, the sequence $(Je_j)$ is weakly null but $((C_\varphi-C_\psi)Je_j)$ is bounded away from zero in norm, where $(e_j)$ is the canonical basis of $c_0$. Thus $C_\varphi-C_\psi$ is not completely continuous. Also $\sum_j Je_j$ is weakly unconditionally Cauchy, since $c_0^*=\ell^1$ and $J$ is bounded. Its image under $C_\varphi-C_\psi$ cannot converge unconditionally because its terms do not tend to zero. Hence $C_\varphi-C_\psi$ is not unconditionally converging.
Since compact operators are both weakly compact and strictly singular, and are also completely continuous and unconditionally converging, the proof is complete.
\end{proof}

Baernstein \cite{Baernstein} and Stroethoff \cite[Theorems~5.1 and~5.3]{Stroethoff} obtained
value distribution characterizations of $\BMOA$ and $\VMOA$. As an application of
Theorem~\ref{thm:main}, we give Nevanlinna counting function characterizations of the essential norm
and compactness of $C_\varphi-C_\psi$.

For a nonconstant bounded analytic function $h$ on $\D$, let $$N_h(w)=\sum_{h(z)=w}\log(1/|z|),$$
where the preimages are counted with multiplicity. The value of $N_h$ at $h(0)$ does not affect its
area integral. We set $N_h=0$ if $h$ is constant. For $a,c\in\D$, put
$h_{a,c}=((C_\varphi-C_\psi)\sigma_c)\circ\sigma_a$ and $\mathcal G_a(z)=\log(1/|\sigma_a(z)|)$.
Define
\[
 \mathcal S((C_\varphi-C_\psi),c)=\sup_{a\in\D} \sup_{w\in\mathbb C\setminus\{h_{a,c}(0)\}} |w-h_{a,c}(0)|^2N_{h_{a,c}}(w).
\]

\begin{proposition}\label{prop:counting}
We have
\begin{equation}\label{eq:joint-counting-essential}
\begin{aligned}
 \norm{C_\varphi-C_\psi}_e^2 &\asymp\limsup_{|c|\to1^-}\sup_{a\in\D}          \int_{\mathbb C}N_{h_{a,c}}\,dA\\
 &=\limsup_{|c|\to1^-}\sup_{a\in\D}          \int_\D\mathcal G_a\,|(C_\varphi-C_\psi\sigma_c)'|^2\,dA.
\end{aligned}
\end{equation}
Put $\mathcal S_\partial(C_\varphi-C_\psi)=\limsup_{|c|\to1^-}\mathcal S(C_\varphi-C_\psi,c)$. Then
{\begin{equation}
 \mathcal S_\partial(C_\varphi-C_\psi)\lesssim\norm{C_\varphi-C_\psi}_e^2,
\end{equation}
}
and 
{\begin{equation} \label{eq:counting-pointwise} \norm{C_\varphi-C_\psi}_e^2\lesssim\mathcal S_\partial(C_\varphi-C_\psi)
             \log\frac{e}{\mathcal S_\partial(C_\varphi-C_\psi)}
 \quad (0<\mathcal S_\partial(C_\varphi-C_\psi)<1).
\end{equation}
}
Moreover, $C_\varphi-C_\psi$ is compact if and only if
\[
 \lim_{|c|\to1^-}\mathcal S(C_\varphi-C_\psi,c)=0.
\]
\end{proposition}

\begin{proof}
We first prove \eqref{eq:joint-counting-essential}. By the Littlewood--Paley identity
\cite[Theorem~6.1]{Girela} and the counting function formula \cite[Lemma~5.2]{Stroethoff}, we have
\begin{equation}\label{eq:littlewood-paley-count}
 \frac12\norm{h-h(0)}_2^2 =\int_\D |h'(z)|^2\log\frac1{|z|}\,dA(z) =\int_{\mathbb C}N_h\,dA
\end{equation}
for every bounded analytic function $h$ on $\D$. Applying \eqref{eq:littlewood-paley-count} to
$h_{a,c}$ and making the change of variables $z=\sigma_a(\zeta)$, we obtain
\begin{equation}\label{eq:counting-identity}
 \frac12\gamma((C_\varphi-C_\psi)\sigma_c,a)^2 =\int_{\mathbb C}N_{h_{a,c}}\,dA =\int_\D\mathcal G_a\,|((C_\varphi-C_\psi)\sigma_c)'|^2\,dA.
\end{equation}
Taking the supremum over $a\in\D$ and then the upper limit as $|c|\to1^-$, we obtain
\eqref{eq:joint-counting-essential} by Theorem~\ref{thm:main}.

We next establish the estimates for $\mathcal S(C_\varphi-C_\psi,c)$. Fix $c\in\D$ and write $S=\mathcal S(C_\varphi-C_\psi,c)$.
For $a\in\D$, put $H=h_{a,c}-h_{a,c}(0)$. Then $H(0)=0$, $|H|\le4$ on $\D$,
$$\norm{H}_2=\gamma((C_\varphi-C_\psi)\sigma_c,a),$$  and
\[
 S=\sup_{a\in\D}\sup_{v\ne0}|v|^2N_H(v).
\]
By Jensen's formula,
\[
 N_H(v)=\lim_{r\to1^-}\int_\T \log\left|1-\frac{H(r\zeta)}{v}\right|\,dm(\zeta), \qquad v\ne0.
\]
Using $\log x\le(x^2-1)/2$ and $H(0)=0$, we obtain
\[
\begin{aligned}
 N_H(v) &\le\frac12\lim_{r\to1^-}\int_\T \left(\left|1-\frac{H(r\zeta)}{v}\right|^2-1\right)
 \,dm(\zeta)=\frac{\norm{H}_2^2}{2|v|^2}.
\end{aligned}
\]
Taking the supremum over $v\ne0$ and $a\in\D$ gives $S\le\frac12M(c)^2$.

For the reverse estimate, Jensen's formula, $|H|\le4$ and the definition of $S$ give
\[
 N_H(v)\le\min\left\{ \log\frac8{|v|},\frac{S}{|v|^2}\right\}, \qquad 0<|v|<4,
\]
while $N_H(v)=0$ for $|v|\ge4$. If $0<S\le1$, splitting the integral in
\eqref{eq:littlewood-paley-count} at $|v|=\sqrt S$
gives
\[
\begin{aligned}
 \norm{H}_2^2  &\le2\int_{|v|<\sqrt S}\log\frac8{|v|}\,dA(v)   +2S\int_{\sqrt S\le|v|<4}\frac{dA(v)}{|v|^2}\\
 &\lesssim S\log\frac eS.
\end{aligned}
\]
Taking the supremum over $a\in\D$ yields $M(c)^2\lesssim S\log(e/S)$.
If $S=0$, then $N_H(v)=0$ for every $v\ne0$, so \eqref{eq:littlewood-paley-count} gives $M(c)=0$.
Taking the upper limit as $|c|\to1^-$ in $S\le\frac12 M(c)^2$ gives
  $$\mathcal S_\partial(C_\varphi-C_\psi)\le\frac12\mathfrak m(C_\varphi-C_\psi)^2.$$ If $0<\mathcal S_\partial(C_\varphi-C_\psi)<1$, then $S\le1$ for all $|c|$ sufficiently close to one. The function $s\mapsto s\log(e/s)$, extended by zero at $s=0$, is continuous and increasing on $[0,1]$. Taking the upper limit in the reverse estimate thus gives $$\mathfrak m(C_\varphi-C_\psi)^2\lesssim\mathcal S_\partial(C_\varphi-C_\psi)\log(e/\mathcal S_\partial(C_\varphi-C_\psi)).$$ If $\mathcal S_\partial(C_\varphi-C_\psi)=0$, the same argument gives $\mathfrak m(C_\varphi-C_\psi)=0$. By Theorem~\ref{thm:main}, these estimates yield \eqref{eq:counting-pointwise}.
The compactness characterization now follows from Theorem~\ref{thm:main}.
\end{proof}

A simple consequence of Theorem~\ref{thm:main} gives a sufficient condition for cancellation in terms of the two symbols alone.

\begin{corollary}\label{cor:rho-sufficient}
With the supremum over the empty set understood as zero,
\[
 \norm{C_\varphi-C_\psi}_e\lesssim
 \lim_{R\to1^-}
 \sup_{\substack{z\in\D\\\max\{|\varphi(z)|,|\psi(z)|\}>R}}
 \rho(\varphi(z),\psi(z)).
\]
In particular, $C_\varphi-C_\psi$ is compact if the limit on the right is zero.
\end{corollary}

\begin{proof}
For $0<R<1$, let $q_R$ be the supremum on the right. If
$\max\{|\varphi(z)|,|\psi(z)|\}\le R$, the M\"obius difference formula gives
\[
 |((C_\varphi-C_\psi)\sigma_c)(z)|\le\frac{2R(1-|c|^2)}{(1-R)^2}.
\]
On the complementary set, M\"obius invariance and
$|z-w|\le2\rho(z,w)$ for $z,w\in\D$ give
$|(T\sigma_c)(z)|\le2q_R$. Hence
\[
 \limsup_{|c|\to1^-}\norm{(C_\varphi-C_\psi)\sigma_c}_*
 \le2\limsup_{|c|\to1^-}\norm{(C_\varphi-C_\psi)\sigma_c}_\infty\le4q_R.
\]
Letting $R\to1^-$ and applying Theorem~\ref{thm:main} proves the assertion.
\end{proof}

\section{Examples}\label{sec:examples}

The pair $(1+z)/2$ and its cubic perturbation appears in \cite[Chapter~9]{CowenMacCluer}. Related examples on
Hardy and Bergman spaces can be found in \cite{MoorhouseToews}. As an application of
Theorem~\ref{thm:main}, we compare the essential norms of the differences arising from quadratic and cubic
perturbations of $(1+z)/2$.

\begin{proposition}\label{prop:compact-cancellation}
Let $0<\varepsilon\le1/32$, $\varphi(z)=(1+z)/2$, and $\psi_k(z)=\varphi(z)-\varepsilon(1-z)^k$ for $k=2,3$.
For each $\chi\in\{\varphi,\psi_2,\psi_3\}$, we have $\norm{C_\chi}_e=1$.
The difference $C_\varphi-C_{\psi_3}$ is compact, and $\norm{C_\varphi-C_{\psi_2}}_e\asymp\varepsilon$ with absolute constants.
\end{proposition}

\begin{proof}
For $h=|1-z|\le2$, we have
$1-|\varphi(z)|^2=(1-|z|^2)/2+h^2/4$. For $k=2,3$,
\[
 1-|\psi_k(z)|^2\ge h^2/4-2\varepsilon h^k-\varepsilon^2h^{2k}  \ge(1/4-4\varepsilon-16\varepsilon^2)h^2\ge7h^2/64 .
\]
Thus the polynomials map $\D$ into $\D$. Each symbol $\chi$ satisfies $\chi(1)=1$ and
$\chi'(1)=1/2$. Taking $c_r=\chi(r)$ in the test $f_{c_r}$ and evaluating the derivative
of $C_\chi f_{c_r}$ at $r$, we obtain from Lemma~\ref{lem:test-bounds} and
\eqref{eq:bloch-derivative} that 
\[
 \norm{C_\chi}_e  \ge\limsup_{r\to1^-}\norm{C_\chi f_{c_r}}_* \ge\lim_{r\to1^-} \frac{(1-r^2)|\chi'(r)|}{1-|\chi(r)|^2}=1.
\]
For the reverse inequality, define the rank-one operator $R_\chi f=f(\chi(0))\mathbf{1}$.
Since $((C_\chi-R_\chi)f)(0)=0$, by \eqref{eq:basic},
\[
 \norm{(C_\chi-R_\chi)f}_{\BMOA} =\norm{C_\chi f}_* \le\norm{f}_* \le\norm{f}_{\BMOA}.
\]
As $R_\chi$ is compact, we obtain $\norm{C_\chi}_e\le1$, which completes the proof.

Set $T_k=C_\varphi-C_{\psi_k}$. We first show that $T_3$ is compact and $\norm{T_2}_e\lesssim\varepsilon$.
For $c,z\in\D$, put $q=1-|c|$. Since $1-|\chi(z)|^2\gtrsim h^2$ for $\chi\in\{\varphi,\psi_2,\psi_3\}$, we have
\[
 |1-\bar c\chi(z)| \ge 1-|c||\chi(z)| \ge \frac{q+1-|\chi(z)|}{2} \gtrsim q+h^2.
\]
Using $|\varphi(z)-\psi_k(z)|=\varepsilon h^k$, we obtain
\[
\begin{aligned}
 |(T_k\sigma_c)(z)| &=\frac{(1-|c|^2)|\varphi(z)-\psi_k(z)|} {|1-\bar c\varphi(z)||1-\bar c\psi_k(z)|}\\
 &\lesssim\varepsilon\frac{qh^k}{(q+h^2)^2} \lesssim\varepsilon q^{(k-2)/2},
\end{aligned}
\]
where the last inequality follows from
\[
 \frac{qh^k}{(q+h^2)^2} =q^{(k-2)/2}\frac{(h/\sqrt q)^k} {(1+(h/\sqrt q)^2)^2}
\]
and the boundedness of $x^k/(1+x^2)^2$ on $[0,\infty)$ for $k=2,3$.
Since $\norm{T_k\sigma_c}_*\le 2\norm{T_k\sigma_c}_\infty$, it follows that
\[
 \norm{T_k\sigma_c}_*  \lesssim\varepsilon(1-|c|)^{(k-2)/2}.
\]
By Theorem~\ref{thm:main}, $T_3$ is compact and
$\norm{T_2}_e\lesssim\varepsilon$.

For the quadratic lower bound, take $z_n=(1-1/n)e^{i/\sqrt n}$, $n\ge2$. Then $\sqrt n(1-z_n)\to-i$ and $n(1-|z_n|^2)\to2$.
The identity for $1-|\varphi|^2$ gives $n(1-|\varphi(z_n)|^2)\to5/4$, so $|\varphi(z_n)|^{n-1}\to e^{-5/8}$.
Also $n(\psi_2(z_n)/\varphi(z_n)-1)\to\varepsilon$, whence $(\psi_2(z_n)/\varphi(z_n))^{n-1}\to e^\varepsilon$.
Factoring out $n\varphi(z_n)^{n-1}$ from $(T_2 z^n)'(z_n)$ and using $\psi_2'(z_n)\to1/2$ yields
\[
 \lim_{n\to\infty}(1-|z_n|^2)|(\varphi^n-\psi_2^n)'(z_n)|      =e^{-5/8}(e^\varepsilon-1).
\]
By \eqref{eq:bloch-derivative} and Lemma~\ref{lem:test-bounds}, this is at most $\norm{T_2}_e$ and at least $e^{-5/8}\varepsilon$.
\end{proof}

The distinction between the two perturbations reflects the boundary contact scale. In fact,
$1-|\varphi(z)|^2=(1-|z|^2)/2+|1-z|^2/4$.
Along the sequence used for the lower bound, $1-|z_n|^2$ and $|1-z_n|^2$ are comparable. The quadratic perturbation has the same order as this scale, whereas the cubic perturbation vanishes to higher order. Thus the order of contact controls cancellation in these examples, even though the individual composition operators have the same essential norm.

\bigskip
\noindent\textbf{Data Availability.} Data sharing is not applicable to this article, as no datasets were generated or analyzed during the current study.

\bigskip

\noindent\textbf{Conflict of interest.} The authors declare no competing interests.
\bigskip

\noindent\textbf{Use of Generative-AI tools declaration.} The authors used artificial intelligence tools for language editing, LATEX formatting, and limited assistance with individual mathematical arguments. The overall proof strategy and mathematical development are the authors’ own. All mathematical content was independently reviewed and verified by the authors, who take full responsibility for the final manuscript.

\end{document}